\RequirePackage{iftex}
\ifpTeX
  \PassOptionsToPackage{dvipdfmx}{graphicx}
  \PassOptionsToPackage{dvipdfmx}{xcolor}
  \PassOptionsToPackage{dvipdfmx}{hyperref}
\fi

\documentclass[12pt,a4paper]{amsart}
\usepackage{amssymb,amsmath,amsthm, mathrsfs, calligra}
\usepackage{enumitem}
\usepackage{mathrsfs}
\usepackage{mathtools}
\usepackage[all,cmtip]{xy}
\usepackage[T1]{fontenc}
\usepackage{xcolor}
\usepackage{physics}
\usepackage{stmaryrd}
\usepackage{appendix}
\usepackage{hyperref}
\usepackage{xr-hyper}
\usepackage{aliascnt} % distinct cleveref types for shared theorem counter
\usepackage{graphicx}
\usepackage{tikz}
\usetikzlibrary{positioning, intersections, calc, arrows.meta,math} %tikzのlibrary
\usepackage{adjustbox}
\usepackage{ytableau}
\hypersetup{
	bookmarksnumbered=true,
	pdfborder={0 0 0},
	colorlinks=true,%
 	linkcolor=blue,
 	anchorcolor=blue,
	citecolor=green,
}
\ifpTeX
  \usepackage{pxjahyper}
\fi
\usepackage[margin=1in]{geometry}

\newtheoremstyle{boldhead}% 名前
  {}% 上のスペース
  {}% 下のスペース
  {\itshape}% 本文フォント
  {}% インデント
  {\bfseries}% 見出しフォント
  {.}% 見出し後の句読点
  { }% 見出し後のスペース
  {}% 見出しの仕様

\theoremstyle{boldhead}
\newtheorem{thm}{Theorem}[section]
\newaliascnt{lem}{thm}
\newtheorem{lem}[lem]{Lemma}
\aliascntresetthe{lem}
\newaliascnt{cor}{thm}
\newtheorem{cor}[cor]{Corollary}
\aliascntresetthe{cor}
\newaliascnt{prop}{thm}
\newtheorem{prop}[prop]{Proposition}
\aliascntresetthe{prop}
\newaliascnt{conj}{thm}

\aliascntresetthe{conj}
\newaliascnt{ques}{thm}

\aliascntresetthe{ques}
\newaliascnt{prob}{thm}

\aliascntresetthe{prob}

\newtheoremstyle{capdef}% 名前
  {}{}{\normalfont}{}{\bfseries}{.}{ }{} 

\theoremstyle{capdef}
\newaliascnt{defn}{thm}
\newtheorem{defn}[defn]{Definition}
\aliascntresetthe{defn}
\newaliascnt{rmk}{thm}
\newtheorem{rmk}[rmk]{Remark}
\aliascntresetthe{rmk}
\newaliascnt{example}{thm}

\aliascntresetthe{example}
\newaliascnt{ex}{thm}

\aliascntresetthe{ex}

\newtheorem*{notation}{Notation and Conventions}
\newtheorem*{AI}{Use of AI}
\newaliascnt{say}{thm}

\aliascntresetthe{say}

\makeatletter
\renewenvironment{proof}[1][Proof]{%
  \par\pushQED{\qed}\normalfont
  \topsep6\p@\@plus6\p@\relax
  \trivlist
  \item[\hskip\labelsep\bfseries #1\@addpunct{.}]%
}{%
  \popQED\endtrivlist\@endpefalse
}
\makeatother

\usepackage[nameinlink,noabbrev]{cleveref}
\crefname{thm}{theorem}{theorems}
\crefname{lem}{lemma}{lemmas}
\crefname{cor}{corollary}{corollaries}
\crefname{prop}{proposition}{propositions}
\crefname{conj}{conjecture}{conjectures}
\crefname{ques}{question}{questions}
\crefname{prob}{problem}{problems}
\crefname{claim}{claim}{claims}
\crefname{defn}{definition}{definitions}
\crefname{rmk}{remark}{remarks}
\crefname{example}{example}{examples}
\crefname{ex}{example}{examples}
\crefname{say}{statement}{statements}
\crefname{step}{step}{steps}
\crefname{appendix}{appendix}{appendices}
\Crefname{appendix}{Appendix}{Appendices}

\crefname{singleappendix}{appendix}{appendices}
\Crefname{singleappendix}{Appendix}{Appendices}
\crefformat{singleappendix}{#2appendix#3}
\Crefformat{singleappendix}{#2Appendix#3}

\DeclareMathOperator{\ct}{ct}

\DeclareMathOperator{\Frac}{Frac}

\DeclareMathOperator{\id}{id}

\DeclareMathOperator{\irr}{irr}

\DeclareMathOperator{\Ker}{Ker}

\DeclareMathOperator{\lgth}{lgth}

\DeclareMathOperator{\mono}{mono}

\DeclareMathOperator{\ord}{ord}

\DeclareMathOperator{\Prox}{Prox}

\DeclareMathOperator{\Quad}{Quad}

\DeclareMathOperator{\sat}{sat}

\DeclareMathOperator{\Spec}{Spec}

\DeclareMathOperator{\supp}{supp}

\DeclareMathOperator{\sHom}{\mathscr{H}\kern -.3pt \mathit{om}}

\DeclareMathOperator{\sGr}{\mathcal{G}\kern -.3pt\mathit{r}}

\newcommand{\bC}{\mathbb{C}}

\newcommand{\bN}{\mathbb{N}}

\newcommand{\bQ}{\mathbb{Q}}
\newcommand{\bR}{\mathbb{R}}

\newcommand{\bZ}{\mathbb{Z}}

\newcommand{\cC}{\mathcal{C}}
\newcommand{\cD}{\mathcal{D}}
\newcommand{\cE}{\mathcal{E}}
\newcommand{\cF}{\mathcal{F}}
\newcommand{\cG}{\mathcal{G}}

\newcommand{\cK}{\mathcal{K}}

\newcommand{\cO}{\mathcal{O}}

\newcommand{\cR}{\mathcal{R}}

\newcommand{\cT}{\mathcal{T}}

\newcommand{\cV}{\mathcal{V}}

\newcommand{\fa}{\mathfrak{a}}

\newcommand{\fm}{\mathfrak{m}}

\newcommand{\fp}{\mathfrak{p}}
\newcommand{\fq}{\mathfrak{q}}

\newcommand{\bsa}{\boldsymbol{a}}

\newcommand{\bse}{\boldsymbol{e}}

\newcommand{\bsr}{\boldsymbol{r}}

\newcommand{\vep}{\varepsilon}
\newcommand{\vph}{\varphi}

  {\end{list}}

\title[Skewness of the valuative tree]{Skewness parametrization of the valuative tree of a two-dimensional regular local ring}
\author{Takahiro Shibata}
\address{Fukushima University, 1, Kanayagawa, Fukushima-city, 960-1296, Japan}
\email{t-shibata@educ.fukushima-u.ac.jp}

\begin{document}

\begin{abstract}
We show that the skewness introduced by Favre and Jonsson 
for the valuative tree of $\bC\llbracket x,y \rrbracket$ 
defines a parametrization of the valuative tree 
of an arbitrary two-dimensional regular local ring.
Constructing the universal dual graph by infinitely near points,
we give a recursive definition of skewness.
We also give formulas relating skewness to intersection multiplicities and curve valuations.
\end{abstract}

\maketitle

%\tableofcontents

%
%
\section{Introduction}

Let $R$ be a two-dimensional regular local ring, 
and let $\cV_R$ be the \textit{valuative tree} of $R$,
that is, the collection of centered real valuations of $R$ with $v(\fm_R)=1$.
For $R=\bC\llbracket x,y \rrbracket$,
Favre and Jonsson \cite{FJ04} showed that $\cV_R$ has a tree structure 
and that the \textit{skewness}
\[
\alpha(v):=\sup_{f\in\fm_R\setminus\{0\}}\frac{v(f)}{\ord_R(f)}
\]
parametrizes the tree.

For general $R$, Granja \cite{Gra07} showed that $\cV_R$ has a rooted tree structure 
and constructed a different parametrization.
Mahboub and Spivakovsky \cite{MS20} also gave a proof of the tree
structure for general $R$ using key polynomials.
The aim of this paper is to show that 
skewness is a parametrization of $\cV_R$ in the general case.

To derive the tree structure of the valuative tree,
there are several approaches such as key polynomials, Puiseux series, or 
the universal dual graph (cf.~\cite{FJ04}).
Here we follow the third approach.
We represent $\cV_R$ as the projective limit of dual graphs,
the \textit{universal dual graph},
which enables us to define the skewness recursively,
as Favre and Jonsson did for $\bC\llbracket x,y \rrbracket$.
For a non-algebraically closed ground field, 
Jonsson explained how the residue degrees of the centers of blowup enter the tree metric (cf.~\cite[7.11]{Jon15}).

We construct the dual graphs algebraically for an arbitrary
two-dimensional regular local ring $R$, including rings of mixed
characteristic. 
Each vertex corresponds to an \textit{infinitely near point}
to $R$, that is, a two-dimensional regular local ring $A$ with
$R\subseteq A\subseteq\Frac R$. 
The recursive definition for skewness
takes the residue degrees into account.
We show that it gives
a parametrization of $\cV_R$ and agrees with the supremum of slopes
(\Cref{thm_graph_parametrizations,thm_graph_alpha_equals_skewness}).

We also extend the following two formulas of Favre and Jonsson
for $\bC\llbracket x,y\rrbracket$ to arbitrary $R$
(see \cite[Lemma 3.56 and Proposition 3.25]{FJ04}).

\begin{thm}[{\Cref{thm_curve_contact}}]
Let $\xi,\eta$ be distinct irreducible germs at $R$.
Then 
\[
\alpha(v_\xi\wedge v_\eta)
=\frac{(\xi\cdot\eta)_R}{\ord_R(\xi)\ord_R(\eta)}.
\]
\end{thm}

\begin{thm}[{\Cref{thm_tree_transform}}]
Let $v \in \cV_R$ and let $\xi$ be an irreducible germ at $R$.
Then
\[
v(\xi)=\ord_R(\xi)\alpha(v\wedge v_\xi).
\]
\end{thm}

\noindent
For $R=k\llbracket x,y\rrbracket$ with $k$ algebraically closed
of arbitrary characteristic, the second formula is stated in
\cite[Proposition~2.4]{Lee26}. In the same setting, Lee identifies the
universal dual graph with the valuative tree as a tree parametrized by
thinness \cite[Theorem~2.6]{Lee26}.
In the complex setting,
these formulas play an important role in valuative analysis and dynamics 
(see \cite{FJ05a}, \cite{FJ05b}, and \cite{FJ07}).

We proceed as follows.
In Sections 2,3 and 4, 
we collect basic results on infinitely near points, curve germs and rooted trees, respectively.
In Section 5, we give a natural isomorphism between the valuative tree and the universal dual graph,
which implies that the valuative tree has a rooted tree structure.
In Section 6, we construct the skewness parametrization on the valuative tree.

\begin{AI}
During the preparation of this paper, the author used ChatGPT (OpenAI)
to discuss and develop proof strategies and to organize the manuscript.
The author independently checked all content and takes full responsibility
for the manuscript.
\end{AI}

\begin{notation}
Here we collect notation and conventions used in this paper.
\begin{itemize}
\item
Throughout the paper, we fix a two-dimensional regular local ring
$R$ with $K:=\Frac R$.

\item
For sets $A,B$, write $A \subset B$ if $A \subseteq B$ and $A \neq B$.

\item
Let $\bN$, $\bN_+$, $\bR_+$ denote the set of non-negative integers, 
the set of positive integers, and the set of positive real numbers, respectively.

\item
For $a,b \in \bZ$ with $a \le b$,
set $\llbracket a,b \rrbracket:=\{n \in \bZ \mid a \le n \le b\}$.

\item
For a local ring $A$, its maximal ideal and residue field are denoted by
$\fm_A$ and $\kappa_A$, respectively.
Its $\fm_A$-adic completion is denoted by $\widehat A$.

\item
For a ring $A$ and an $A$-module $M$,
let $\lgth_A(M)$ denote the length of $M$.

\item
For a noetherian local ring $A$, an $\fm_A$-primary ideal $\fa \subseteq A$,
and a finite $A$-module $M$,
let $e_A(\fa,M)$ denote the associated Hilbert--Samuel multiplicity.

\item
For a ring $A$, a \textit{valuation} of $A$ is a map
\[
v:A\to\Gamma\cup\{\infty\},
\]
where $\Gamma$ is an ordered abelian group, such that
$v(0)=\infty$, $v(1)=0$, and
\[
v(fg)=v(f)+v(g),\quad
v(f+g)\ge\min\{v(f),v(g)\}
\quad(f,g\in A).
\]
If $\Gamma=\bR$, it is called a \textit{real valuation}.

\item
For a valuation $v$ of a field $F$,
let $(\cO_v,\fm_v)$ denote the associated valuation ring.

\item
For a regular local ring $A$ and $a\in A\setminus\{0\}$,
let $\ord_A(a)$ be the largest nonnegative integer $n$
such that $a\in\fm_A^n$.
Set $\ord_A(0):=\infty$.
Then $\ord_A$ extends to a valuation of $\Frac A$.

\item
For a valuation $v$ of a ring $A$, its \textit{support} is 
$\supp_A(v):=\{f\in A\mid v(f)=\infty\}$.
Note that we do not assume $\supp_A(v)=0$ in the definition of valuations.

\item
A valuation is \textit{non-negative} if it takes non-negative values.

\item
For a non-negative valuation $v$ of a ring $A$, its \textit{center} is 
$\ct_A(v):=\{f\in A\mid v(f)>0\}$.

\item
A valuation $v$ of a local ring $A$ is \textit{non-trivial} if $\supp_A(v) \neq \fm_A$,
and is \textit{centered} if it is non-negative and $\ct_A(v)=\fm_A$.

\item
For a non-negative valuation $v$ of a ring $A$ and a finitely generated ideal
$I\subseteq A$, set $v(I):=\min\{v(f)\mid f\in I\}$.

\item
Let $v$ be a non-trivial centered real valuation of a noetherian local ring $A$.
Then $v$ extends uniquely to a non-trivial centered real valuation of $\widehat{A}$.
So we will freely consider $v(\phi)$ for $\phi \in \widehat{A}$.

\item
Let $\widehat{\cV}_R$ denote the collection of non-trivial centered real valuations  of $R$.
It is equipped with the order $v \le w$ defined as $v(f) \le w(f)$ for all $f \in R$,
and the weakest topology such that $v \mapsto v(f)$ is continuous for all $f \in R$.

\item
Let $\cV_R$ denote the subspace of $\widehat{\cV}_R$ consisting of normalized valuations:
\[
\cV_R:=\{v\in\widehat{\cV}_R\mid v(\fm_R)=1\}.
\]

\item
An \textit{infinitely near point} to $R$ is a two-dimensional regular local ring
$A$ such that $R\subseteq A\subseteq K$.
Let $\Omega_R$ denote the collection of infinitely near points to $R$.

\item
For $A\in\Omega_R$, 
a \textit{curve germ} at $A$ is a nonzero principal ideal
of $\widehat A$.
Let $\cG_A$ denote the collection of curve germs at $A$.

\item
A curve germ $\xi\in\cG_A$ is proper if $\xi\ne(1)$,
and is irreducible if it is a prime ideal.
Let $\cG_A^{\irr}$ denote the collection of irreducible curve germs at $A$.

\item
A curve germ $\xi \in \cG_A$ is regular if $\ord_A(\xi)=1$.

\end{itemize}
\end{notation}

\section{Infinitely near points}

We recall the algebraic description of infinitely near points 
to the two-dimensional regular local ring $R$.
For details, see \cite{MF11}.

\subsection{Quadratic transforms and quadratic sequences}

\begin{defn}\label{defn_quadtr}
Let $A\in\Omega_R$.
A \textit{quadratic transform of $A$} is a local ring 
of the form $B=A[\fm_A x^{-1}]_{\fp}$ 
for a regular parameter $x \in A$ and
$\fp\in\Spec A[\fm_A x^{-1}]$ with $\fp\cap A=\fm_A$.

For $A,B \in \Omega_R$, write $A \prec_q B$ if $B$ is a quadratic transform of $A$.
\end{defn}

We use the following description of quadratic transforms (cf.~\cite[(2.2)--(2.5)]{MF11}).

\begin{prop}\label{prop_Abh15}\label{prop_quadtrpresreg}
\label{prop_writequadtr}\label{prop_monotrproperty}\label{prop_excdivpara}
Let $A\in\Omega_R$, let $x,y$ be a regular system of parameters of $A$,
and set $S:=A[y/x]$.
\begin{enumerate}[label=\rm{(\arabic*)}]
\item
$\fm_A S=xS$.
\item
$S/\fm_A S=\kappa_A[t]$, where $t$ is the image of $y/x$ and it is transcendental over $\kappa_A$.
\item
$S_{\fm_AS}=\cO_{\ord_A}$.
\item
Any maximal ideal $\fp$ of $S$ containing $xS$ is of the form $\fp=(x,P(y/x))$,
where $P\in A[T]$ is monic and its reduction in $\kappa_A[T]$ is
irreducible.
\end{enumerate}
\end{prop}

The following result is fundamental for our treatment of infinitely near points.

\begin{thm}[Local factorization theorem, {\cite[Theorem 3]{Abh56v}}]\label{thm_uniquequadseq}
For $A,B\in\Omega_R$ with $A\subseteq B$, there exists a unique sequence
\[
A=A_0\prec_q A_1\prec_q\cdots\prec_q A_n=B.
\]
This is the \textit{quadratic sequence from $A$ to $B$}.
\end{thm}

For $A\in\Omega_R$, write $\Quad(A)$ for the quadratic sequence from $R$ to $A$.

\begin{defn}\label{defn_predecessor}
Let $A \in \Omega_R \setminus \{R\}$.
Write $\Quad(A)=(A_i)_{i=0}^n$.
Its \textit{predecessor} is $A^-:=A_{n-1}$.
An element $x\in A^-$ such that $\fm_{A^-}A=xA$ 
is called an \textit{exceptional parameter of $A$}.
\end{defn}

\begin{prop}\label{prop_prop_quadtrpresreg2}
Let $A \in \Omega_R \setminus \{R\}$ 
and let $x$ be an exceptional parameter of $A$.
Then $A$ is a localization of $A^-[\fm_{A^-}x^{-1}]$.
\end{prop}

Given a centered valuation, we can define the quadratic transform along it.

\begin{defn}\label{defn_quadtr_v}
Let $A \in \Omega_R$ and let $v$ be a non-trivial centered valuation of $A$.
Choose $x \in A$ with $v(x)=v(\fm_A)$,
then $v$ extends to $A[\fm_A x^{-1}]$.
Set
\[
Q_v(A):=A[\fm_Ax^{-1}]_\fp,\quad \fp:=\ct_{A[\fm_Ax^{-1}]}(v),
\]
which is called the \textit{quadratic transform of $A$ along $v$}.

Note that $Q_v(A)$ is independent of the choice of $x$,
and $v$ extends to a non-trivial centered valuation of $Q_v(A)$.
Note also that $\dim Q_v(A)=1$ if and only if $v$ is a positive multiple of $\ord_A$.
\end{defn}

\begin{defn}\label{defn_ithquadtr_v}
Let $A \in \Omega_R$ and let $v$ be a non-trivial centered valuation of $A$.
Define recursively 
\[
A_0^v:=A,\quad A_{i+1}^v:=Q_v(A_i^v) \quad (i \ge 0)
\]
as long as the quadratic transform is two-dimensional.
\end{defn}

\begin{prop}\label{lem_quaddetbyval}
Let $A \in \Omega_R$, let $B$ be a quadratic transform of $A$, 
and let $v$ be a non-trivial centered valuation of $B$ such that $v(\fm_A)<\infty$.
Then $B=Q_v(A)$.
\end{prop}

\begin{proof}
Write $B=A[\fm_Ax^{-1}]_\fp$. 
For $a\in\fm_A$ we have $a/x\in B$,
so $v(x)=v(\fm_A)<\infty$. 
Moreover, $\fp$ is the center of $v$ on $A[\fm_Ax^{-1}]$.
So $B=Q_v(A)$.
\end{proof}

\begin{prop}\label{prop_quadtrprox}
Let $A,B \in \Omega_R$ with $A \prec_q B$.
Then $B\subseteq\cO_{\ord_A}$ and $\ct_B(\ord_A)=\fm_A B$.
\end{prop}

\begin{proof}
This follows from \Cref{prop_quadtrpresreg}.
\end{proof}

\subsection{Strict transforms of curve germs}

\begin{defn}\label{defn_strtr}
For $A,B\in\Omega_R$ with $A\prec_q B$ and
$\xi=(\phi)\in\cG_A$, the \textit{strict transform of $\xi$ to $B$} is
\[
\xi^B:=(\phi/x^r)\widehat B,
\quad r:=\ord_A(\xi),
\]
where $x\in A$ is an exceptional parameter of $B$.
This is independent of the choices of $\phi$ and $x$.

For $C\in\Omega_R$ with $A\subseteq C$, the strict transform $\xi^C$
is defined by iteration along the quadratic sequence from $A$ to $C$.
\end{defn}

\begin{prop}\label{prop_principalstricttransform}
Let $A,B \in \Omega_R$ with $A \prec_q B$,
let $x$ be an exceptional parameter of $B$, and let $\xi \in \cG_A$.
Then $\xi^B \not\subseteq x\widehat B$.
\end{prop}

\begin{proof}
Write $\xi=(\phi)$ and set $r:=\ord_A(\xi)$,
then $\xi^B=(\phi/x^r)$.
Choose $f\in A$ such that $\phi-f\in\fm_{\widehat A}^{r+1}$.
Then $g:=f/x^r\in B$ and $\ord_A(g)=0$.
By \Cref{prop_quadtrprox}, $\ct_B(\ord_A)=\fm_A B=xB$ 
and so $g\notin xB$.
By faithful flatness of $B\to\widehat B$, it follows that
$g\notin x\widehat B$.
On the other hand, $\fm_{\widehat A}\widehat B=x\widehat B$ gives 
$\phi/x^r-g\in x\widehat B$.
Thus $\phi/x^r\notin x\widehat B$.
\end{proof}

\subsection{Proximity}

\begin{defn}\label{defn_proximity}
For $A,B\in\Omega_R$, we say that $B$ is \textit{proximate} to $A$, 
and write $A\prec B$, 
if $A\subset B\subseteq\cO_{\ord_A}$.
For $A \in \Omega_R$, write $\Prox(A)$ for the collection of the points in $\Omega_R$ to which $A$ is proximate.
\end{defn}

\begin{defn}\label{defn_adj}
For $A,B\in\Omega_R$, write $A \leftrightarrow B$ if either $A \prec B$ or $B \prec A$ holds.
\end{defn}

\begin{defn}\label{defn_exc_curve}
For $A,B \in \Omega_R$ with $A\subset B$, 
set $E_A^B:=\ct_B(\ord_A)$ when $A\prec B$, and
$E_A^B:=B$ otherwise. 
Set $\cE_A^B:=E_A^B\widehat{B}$, which is a curve germ at $B$.
\end{defn}

\begin{rmk}\label{rmk_quadprox}
Let $A,B \in \Omega_R$.
By \Cref{prop_quadtrprox}, if $A \prec_q B$, then $A \prec B$ 
and $E_A^B$ is generated by any exceptional parameter of $B$.
\end{rmk}

\begin{defn}\label{defn_exc_germ}
Let $A,B \in \Omega_R$ with $A \subseteq B$.
A curve germ $\xi \in \cG_B$ is \textit{exceptional over $A$} 
if every irreducible component is of the form $\cE_C^B$ with $A \subseteq C \prec B$.
Otherwise, $\xi$ is \textit{non-exceptional over $A$}.
\end{defn}

We collect the standard proximity properties used below.
For proofs, see \cite[\S\S2--3]{MF11}.

\begin{prop}\label{prop_proxbelow}\label{prop_exccurvereg}
\label{prop_transofexceptional}\label{prop_twoprox}\label{prop_uniquesatellite}
\label{lem_proxcriterion}
For $A,B,C \in \Omega_R$, the following hold.
\begin{enumerate}[label=\rm{(\arabic*)}]
\item
If $A\subset B\subset C$ and $A\prec C$, then $A\prec B$.
\item
If $A\prec B$, then the ideal $E_A^B$ is generated by a regular parameter.
\item
If $A\subset B\subset C$, then $(E_A^B)^C=E_A^C$.
\item
If $A \neq R$, then $1\le|\Prox(A)|\le2$.
\item
If $\Prox(A)=\{B,C\}$, generators of $E_B^A,E_C^A$ form a regular
system of parameters.
\item
If $A\leftrightarrow B$, there exists a unique point $D \in\Omega_R$ such that 
$\Prox(D)=\{A,B\}$.
Such $D$ is denoted by $\sat(A,B)$.
\end{enumerate}
\end{prop}

\begin{defn}\label{defn_free_satellite}
A point $A \in \Omega_R$ is \textit{free} if $|\Prox(A)|\le1$, and
\textit{satellite} otherwise. 
In particular, $R$ is free.
\end{defn}

\section{Curve germs}\label{sec_curve_germs}

We recall basic facts on curve germs used below.

\subsection{Multiplicities and intersection multiplicities}

\begin{defn}\label{defn_mult_germ}
For $A,B \in \Omega_R$ with $A\subseteq B$ and $\xi\in\cG_A$, 
the \textit{multiplicity of $\xi$ at $B$} is 
\[
\mu_B(\xi):=\ord_B(\xi^B).
\]
\end{defn}

\begin{defn}\label{defn_int_mult}
For $A \in \Omega_R$ and $\xi,\eta\in\cG_A$, 
the \textit{intersection multiplicity of $\xi$ and $\eta$} is
\[
(\xi\cdot\eta)_A:=\lgth_{\widehat A}\widehat A/(\xi+\eta).
\]
\end{defn}

\begin{defn}\label{defn_m_xi}
For $A \in \Omega_R$, $\xi\in\cG_A^{\irr}$ and $f\in\widehat A$, set
\[
m_\xi(f):=\lgth_{\widehat A}\widehat A/(\xi+(f)).
\]
\end{defn}

\begin{defn}\label{defn_germ_coord_ring}
For $A \in \Omega_R$ and a curve germ $\xi\in\cG_A$, set $\cR(\xi):=\widehat A/\xi$.
If $\xi$ is irreducible, let $\cK(\xi)$ be the quotient field of $\cR(\xi)$ and
let $\cV(\xi)$ be the integral closure of $\cR(\xi)$ in $\cK(\xi)$.
Then $\cV(\xi)$ is a DVR finite over $\cR(\xi)$,
since $\cR(\xi)$ is a one-dimensional complete noetherian local domain. 
\end{defn}

\begin{lem}\label{lem_cV_over_cR}
Let $A \in \Omega_R$ and $\xi\in\cG_A^{\irr}$.
The $\cR(\xi)$-module $\cV(\xi)/\cR(\xi)$ has finite length.
\end{lem}

\begin{proof}
Set $D:=\cR(\xi)$, $V:=\cV(\xi)$.
Since $V$ is a finite $D$-module with $\Frac(D)=\Frac(V)$,
there exists $d\in D \setminus \{0\}$ such that $dV\subseteq D$.
Thus $V/D$ is a finite $D/dD$-module.
Now $D/dD$ is artinian, so $V/D$ has finite length as a $D/dD$-module,
and so as a $D$-module.
\end{proof}

\begin{prop}\label{prop_lgthval}\label{prop_relmultval}
\label{prop_curvemultnormalization}
Let $A \in \Omega_R$ and $\xi\in\cG_A^{\irr}$.
For $a \in\widehat A$ with the image $\overline{a} \in\cR(\xi)$, 
we have 
\[
m_\xi(a)=[\kappa_{\cV(\xi)}:\kappa_A]\ord_{\cV(\xi)}(\overline{a}),\quad
\mu_A(\xi)=m_\xi(\fm_A).
\]
In particular, $m_\xi$ is a centered real valuation of $A$.
\end{prop}

\begin{proof}
Set $D:=\cR(\xi)$, $V:=\cV(\xi)$, and $f:=[\kappa_V:\kappa_A]$.
By \Cref{lem_cV_over_cR}, $V/D$ has finite length as a $D$-module.
For $\overline a\neq0$, the snake lemma applied to
multiplication by $\overline a$ on
$0\to D\to V\to V/D\to0$ gives
\[
m_\xi(a)
=\lgth_D(D/\overline aD)
=\lgth_D(V/\overline aV)
=f \lgth_V(V/\overline{a}V)
=f\ord_V(\overline a).
\]
If $\overline a=0$, both sides are $\infty$.

Set $r:=\mu_A(\xi)$ and $s:=\ord_V(\fm_D)$.
By the first equality and $\fm_D=\fm_A D$, we have $m_\xi(\fm_A)=fs$.
Since $D=\widehat A/\xi$ with $\mu_A(\xi)=r$,
we have $e_D(\fm_D,D)=r$.
Since $V/D$ has finite length, its Hilbert--Samuel polynomial
is constant.
So the short exact sequence $0 \to D \to V \to V/D \to 0$ gives 
$r=e_D(\fm_D,V)$.

Let $\pi$ be a uniformizer of $V$.
Then $\fm_DV=\pi^sV$.
Since $\pi^iV/\pi^{i+1}V\cong\kappa_V$ for every $i\ge0$
and $\lgth_D(\kappa_V)=f$, we obtain
\[
\lgth_D(V/\fm_D^nV)
=\lgth_D(V/\pi^{sn}V)
=fsn
\quad(n\ge1).
\]
Consequently, $e_D(\fm_D,V)=fs$, and therefore
\[
\mu_A(\xi)=r=fs=m_\xi(\fm_A). \qedhere
\]
\end{proof}

\begin{defn}\label{defn_higher_strtr}
For $A \in \Omega_R$ and $\xi\in\cG_A^{\irr}$, write
\[
Q_\xi(A):=Q_{m_\xi}(A),\quad
A_i^\xi:=A_i^{m_\xi},\quad
\xi^{(i)}:=\xi^{A_i^\xi}.
\]
\end{defn}

\subsection{Resolution for curve germs}

\begin{prop}\label{prop_irrstrtr}
Let $A \in \Omega_R$, $\xi\in\cG_A^{\irr}$ and $B:=Q_\xi(A)$.
Then $\eta:=\xi^B$ is irreducible, and the induced map
$\cR(\xi)\to\cR(\eta)$ is injective, finite and birational.
\end{prop}

\begin{proof}
Choose regular parameters $x,y$ of $A$ with $m_\xi(x)=m_\xi(\fm_A)$. 
Set $t:=y/x$, $S:=A[t]$, and $T:=\widehat A[t]$.
Then $B=S_\fp$, where $\fp=\ct_S(m_\xi)$.
By \Cref{prop_relmultval}, $\tau:=\overline y/\overline x \in \cV(\xi)$.
So, setting $\cR':=\cR(\xi)[\tau]$,
the inclusion map $\cR(\xi) \hookrightarrow \cR'$ is injective, finite and birational.
As a finite domain over a complete local ring, $\cR'$ is complete and local.

Write $\xi=(\phi)$ and set $r:=\mu_A(\xi)$, $\psi:=\phi/x^r$. 
Then $\eta=(\psi)$.
Set $\cT:=T/\psi T$ with $\pi: T \to \cT$ the quotient map.
Consider the natural surjective homomorphism $\pi': T \to \cR'$.
Any element  of $T$ can be written as $f=\alpha x^{-n}$ 
with $n \ge r$ and $\alpha \in \fm_{\widehat{A}}^n$.
Moreover, for $n\ge r$, we have 
$\xi \cap\fm_{\widehat{A}}^n=\xi \fm_{\widehat{A}}^{n-r}$.
Hence $\Ker(\pi')=\psi T$ and so $\cT \cong \cR'$,
which is an isomorphism of  $\cR(\xi)$-algebras.

It suffices to show that $\cR(\eta)$ is isomorphic to $\cT$ over $\cR(\xi)$.
Since $t\in B$, the homomorphism $\widehat{A}[1/x]\to\widehat{B}[1/x]$
restricts to a homomorphism $\theta: T\to \widehat{B}$.
This induces an $\cR(\xi)$-homomorphism $\alpha: \cT \to \cR(\eta)$.

Consider the natural homomorphism $S \to \cT$.
By \Cref{prop_relmultval}, $\fp=\ct_S(m_\xi)$ is the inverse
image of $\fm_{\cV(\xi)}$ under $S\to\cR'\subseteq\cV(\xi)$.
Since $\cV(\xi)$ is integral over the local ring $\cR'$, 
we have $\fm_{\cV(\xi)}\cap\cR'=\fm_{\cR'}$.
Thus, under the isomorphism $\cT \cong \cR'$, 
the inverse image of $\fm_{\cT}$ in $S$ is $\fp$.
Hence $S\to\cT$ extends to a local homomorphism $B\to\cT$ and,
since $\cT$ is complete, to a local homomorphism $\beta_0:\widehat B \to \cT$.
The composite $\beta_0 \circ \theta: T \to \cT$ coincides with $\pi$ 
on $A[t]$.
Then they are equal by continuity.
In particular, $\beta_0(\theta(\psi))=0$.
Thus $\beta_0$ induces a local homomorphism
$\beta:\cR(\eta)\to\cT$ with $\beta\circ\alpha=\id_{\cT}$.

Since $\beta$ is local and $\beta\circ\alpha=\id_{\cT}$, $\alpha$ is local as well. 
Hence $\alpha\circ\beta$ is continuous.
It fixes the images of $A$ and $t$, and therefore the image of
$B=A[t]_\fp$. 
Since this image is dense in $\cR(\eta)$, we obtain
$\alpha\circ\beta=\id_{\cR(\eta)}$.
Thus $\cR(\eta)\cong\cT$ as $\cR(\xi)$-algebras.
\end{proof}

\begin{prop}\label{prop_proper_tr}
Let $A,B\in\Omega_R$ with $A\subseteq B$ and let
$\xi\in\cG_A^{\irr}$.
Then $\xi^B$ is proper if and only if $B=A_i^\xi$ for some $i$.
\end{prop}

\begin{proof}
First, assume that  $A\prec_q B$ and $\xi^B$ is proper.
Let $x$ be an exceptional parameter of $B$.
Then $\xi^B \not\subseteq x \widehat{B}$ by \Cref{prop_principalstricttransform}.
Choose an irreducible component $\eta$ of $\xi^B$ and set $v:=m_\eta$.
Now $\eta$, $x \widehat{B}$ are distinct height-one prime ideals,
so $x \not\in \eta$.
Then $B=Q_v(A)$ by \Cref{lem_quaddetbyval}.
We have $\supp_{\widehat{A}}(v)=\xi$,
for it contains $\xi$ but does not contain $x$, so it is not
the maximal ideal of $\widehat A$.

Therefore $v$ induces a non-trivial centered valuation of $\cR(\xi)$.
Its valuation ring dominates the DVR $\cV(\xi)$, so they are equal.
Then $v$ is a positive multiple of $m_\xi$ on $\cR(\xi)$ (cf.~\Cref{prop_relmultval}),
which shows $B=Q_v(A)=Q_\xi(A)$.
The converse and irreducibility follow from \Cref{prop_irrstrtr}.
Applying the above result successively along the quadratic sequence, 
the general case follows.
\end{proof}

\begin{prop}\label{prop_distinct_gems}
Let $A,B\in\Omega_R$ with $A\subseteq B$ and let
$\xi,\eta\in\cG_A^{\irr}$ be distinct.
If $\xi^B, \eta^B$ are proper, then they are also distinct.
\end{prop}

\begin{proof}
Let us show that $\xi=\eta$, assuming $\xi^B=\eta^B \neq (1)$.
We may assume that $A\prec_q B$.
Set $\cR:=\cR(\xi^B) \ (=\cR(\eta^B))$.
By \Cref{prop_irrstrtr},
both $\xi, \eta$ are the kernel of the homomorphism $\widehat{A} \to \cR$,
so they are equal.
\end{proof}

%\begin{prop}\label{prop_multgermdecrease}
%Let $A,B\in\Omega_R$ with $A\subseteq B$ and let $\xi\in\cG_A$.
%Then
%\[
%\mu_A(\xi)\ge[\kappa_B:\kappa_A]\mu_B(\xi).
%\]
%\end{prop}
%
%\begin{proof}
%We may assume that $\xi\in\cG_A^{\irr}$ with $\xi^B\ne(1)$.
%Due to \Cref{prop_irrstrtr}, we may identify $\cV(\xi)$ with $\cV(\xi^B)$.
%Since $B$ dominates $A$, we have
%$\fm_A \cV(\xi)\subseteq\fm_B \cV(\xi)$.
%Hence \Cref{prop_curvemultnormalization} gives
%\[
%\begin{aligned}
%\mu_A(\xi)
%&=[\kappa_{\cV(\xi)}:\kappa_A]\ord_{\cV(\xi)}(\fm_A)\\
%&\ge[\kappa_{\cV(\xi)}:\kappa_B][\kappa_B:\kappa_A]\ord_{\cV(\xi)}(\fm_B)\\
%&=[\kappa_B:\kappa_A]\mu_B(\xi). \qedhere
%\end{aligned}
%\]
%\end{proof}

\begin{prop}\label{prop_resolution_branch}
For $A\in\Omega_R$ and $\xi\in\cG_A^{\irr}$, the germ $\xi^{(i)}$
is regular for all sufficiently large $i$.
\end{prop}

\begin{proof}
Set $D_i:=\cR(\xi^{(i)})$.
By \Cref{prop_irrstrtr}, we may regard
\[
D_0\subseteq D_1\subseteq D_2\subseteq\cdots\subseteq \cV(\xi).
\]
By \Cref{lem_cV_over_cR}, $\cV(\xi)/D_0$ has finite length as a $D_0$-module.
So there exists $N$ such that $D_N=D_{N+1}$.
Choose an exceptional parameter $x$ of $A_{N+1}^\xi$.
Then we have 
\[
\fm_{D_N}=\fm_{D_N}D_{N+1}=xD_{N+1}=xD_N,
\]
so $\fm_{D_N}$ is principal. 
This means that $D_N$ is a DVR, so $D_N=\cV(\xi)$.
Consequently, $D_i=\cV(\xi)$ and hence
$\xi^{(i)}$ is regular for every $i\ge N$.
\end{proof}

\subsection{Noether's formula}

\begin{prop}[Noether's formula, cf.~{\cite[Lemma (6.4)]{MF11}}]\label{prop_noether_formula}
Let $A \in \Omega_R$.
For $\xi,\eta\in\cG_A$ without a common irreducible component,
\[
(\xi\cdot\eta)_A
=\sum_{\substack{B\in\Omega_R\\A\subseteq B}}
[\kappa_B:\kappa_A]\mu_B(\xi)\mu_B(\eta).
\]
\end{prop}

\begin{proof}
The assertion is trivial for a unit germ and additive under products,
so we may assume that $\xi,\eta$ are irreducible.
Set $B:=Q_\xi(A)$ and $f:=[\kappa_B:\kappa_A]$.
Choose an exceptional parameter $x$ of $B$.
By \Cref{prop_relmultval}, we have $m_\xi(x)=\mu_A(\xi)$.

Write $\eta=(\psi)$ and set $s:=\mu_A(\eta)$, then $\eta^B=(\psi/x^s)$.
By \Cref{prop_irrstrtr}, 
the rings $\cR(\xi)$ and $\cR(\xi^B)$ have the same normalization.
Hence, by \Cref{prop_relmultval}, we have
\[
m_\xi(\alpha)=f m_{\xi^B}(\alpha) \quad (\alpha \in \cK(\xi)).
\]
So we have
\[
\begin{aligned}
(\xi\cdot\eta)_A
&=m_\xi(\psi)\\
&=s m_\xi(x)+f m_{\xi^B}(\psi/x^s)\\
&=\mu_A(\xi)\mu_A(\eta)
  +f(\xi^B\cdot\eta^B)_B.
\end{aligned}
\tag{$*$}
\]

Iterate ($*$) along the sequence $(A_i^\xi)_{i\ge0}$.
As long as $\eta^{A_i^\xi}$ is proper,
the intersection multiplicity 
$(\xi^{A_i^\xi}\cdot\eta^{A_i^\xi})_{A_i^\xi}$ strictly decreases.
Thus $\eta^{A_n^\xi}=(1)$ for some $n$, and iteration yields
\[
(\xi\cdot\eta)_A
=
\sum_{i=0}^{n-1}
[\kappa_{A_i^\xi}:\kappa_A]\,
\mu_{A_i^\xi}(\xi)\mu_{A_i^\xi}(\eta).
\]
By \Cref{prop_proper_tr}, $\mu_B(\xi)=0$ for every $B\supseteq A$
outside this sequence.
Moreover, $\mu_{A_i^\xi}(\eta)=0$ for every $i\ge n$.
Hence this is the desired formula.
\end{proof}

The following is an immediate consequence of Noether's formula.

\begin{cor}\label{cor_separation_germs}
Let $A \in \Omega_R$ and let $\xi,\eta \in \cG_A^{\irr}$ be distinct.
Then $A_i^\xi=A_i^\eta$ for only finitely many $i$.
\end{cor}

\subsection{Transverse germs and curvettes}

\begin{defn}\label{defn_trans}
Let $A \in \Omega_R$ and let $\xi,\eta\in\cG_A^{\irr}$ be regular germs.
We say that \textit{$\xi$ is transverse to $\eta$} if $\xi+\eta=\fm_{\widehat A}$.
\end{defn}

\begin{defn}\label{defn_trans_at_A}
Let $A \in \Omega_R$ and let $\xi\in\cG_A^{\irr}$.
\begin{enumerate}[label=\rm{(\arabic*)}]
\item
We say that $\xi$ is a \textit{transverse germ at $A$}
if $Q_\xi(A)$ is free and $\xi^{Q_\xi(A)}$ is transverse to $\cE_A^{Q_\xi(A)}$.
\item
We say that $\xi$ is a \textit{curvette at $A$} 
if $Q_\xi(A)$ is free and $\mu_A(\xi)=1$.
\end{enumerate}
\end{defn}

\begin{rmk}\label{rmk_reg_transverse}
Let $A \in \Omega_R$ and $\xi \in \cG_A^{\irr}$ be a regular germ with $B:=Q_\xi(A)$,
then $\xi^B$ is transverse to $\cE_A^B$.
So every curvette at $A$ is a transverse germ at $A$.
\end{rmk}

\begin{prop}\label{prop_eventual_curvette}
For any $A \in \Omega_R$ and $\xi\in\cG_A^{\irr}$ which is non-exceptional over $R$, 
the germ $\xi^{(i)}$ is a curvette at $A_i^\xi$ for all sufficiently large $i$.
\end{prop}

\begin{proof}
By \Cref{prop_resolution_branch}, 
there exists a non-negative integer $N$ such that
$\xi^{(i)}$ is regular for all $i\ge N$.
Moreover, $\xi^{(N)}$ is non-exceptional over $R$ due to 
\Cref{prop_principalstricttransform,prop_proper_tr}.

Let $\cE$ be an irreducible exceptional curve germ at $B:=A_N^\xi$ with $(\xi^B \cdot \cE)_B>0$.
Then, setting $C:=A_{N+1}^\xi$, 
\Cref{prop_noether_formula} implies that $(\xi^C \cdot \cE^C)_C<(\xi^B \cdot \cE)_B$.
So there exists $M \ge N$ such that 
$A_M^\xi$ is free and $\xi^{(M)}$ is transverse to the unique exceptional curve germ.
Then $\xi^{(i)}$ is a curvette for all $i \ge M$.
\end{proof}

\begin{prop}\label{prop_lift_curve_germ}
Let $A,B\in\Omega_R$ with $A\subseteq B$,
and let $\eta\in\cG_B^{\irr}$ be non-exceptional over $A$.
Then there exists $\xi\in\cG_A^{\irr}$ such that $\xi^B=\eta$.
\end{prop}

\begin{proof}
We may assume that  $A\neq B$. 
The curve germ $\fm_A\widehat B \in \cG_B$ is exceptional over $A$.
Since $\eta$ is non-exceptional over $A$, we have $\fm_A \cR(\eta) \ne0$.
So $\fm_A \cR(\eta)$ is a primary ideal.
Thus $\cR(\eta)$ is complete for the $\fm_A \cR(\eta)$-adic topology, 
and $\cR(\eta)/\fm_A \cR(\eta)$ is finite-dimensional over $\kappa_A$,
since $[\kappa_B:\kappa_A]<\infty$.
The complete Nakayama lemma therefore shows that
$\cR(\eta)$ is finite over $\widehat A$.
Consequently, $\xi:=\Ker(\widehat A \to \cR(\eta))$ 
is a height-one prime ideal of $\widehat A$,
that is, $\xi\in\cG_A^{\irr}$.

We may write $\xi\widehat B=\xi' \xi^B$ with $\xi'$ exceptional over $A$.
Now $\xi' \not\subseteq \eta$ and $\xi\widehat B\subseteq\eta$,
so the primality of $\eta$ gives $\xi^B\subseteq\eta$.
In particular, $\xi^B\ne(1)$.
Then \Cref{prop_irrstrtr} implies that 
$\xi^B$ is an irreducible germ at $B$.
Hence $\xi^B=\eta$.
\end{proof}

\begin{prop}\label{prop_transverse_exist}
Let $A \in\Omega_R$ and let $\cF$ be a finite
set of two-dimensional quadratic transforms of $A$.
There exists a transverse germ $\xi\in\cG_A^{\irr}$ which is non-exceptional over $R$ and  $Q_\xi(A)\notin\cF$.
\end{prop}

\begin{proof}
Note that $A$ admits infinitely many two-dimensional quadratic transforms due to \Cref{prop_quadtrpresreg} (4).
Choose a free point $B \in \Omega_R \setminus \cF$ with $A \prec_q B$ 
and let $x,y$ be a regular system of parameters of $B$ with $x$ an exceptional parameter.
Then $\eta:=(y) \in \cG_B^{\irr}$ is transverse to $\cE_A^B$.
By \Cref{prop_lift_curve_germ}, there exists $\xi \in \cG_A^{\irr}$ such that $\xi^B=\eta$.
\Cref{prop_proper_tr} implies $B=Q_\xi(A)$.
Since $B$ is free, $\xi$ is not exceptional over $R$.
\end{proof}

\section{Rooted trees}\label{sec_rooted_trees}

We collect basic definitions and facts on rooted trees.
For references, see \cite{FJ04} and \cite{Jon15}.

\begin{defn}\label{defn_rooted_tree}
A (complete and non-metric) \textit{rooted tree} is a partially ordered set $(X,\le)$ 
with the minimum $o$, called the \textit{root}, satisfying the following conditions.
\begin{enumerate}[label=\rm{(\arabic*)}]
\item For every $x\ne o$, the set $[o,x]:=\{z\in X\mid z\le x\}$
is order-isomorphic to $[0,1]$.
\item Every pair $x,y\in X$ has the infimum $x\wedge y:=\inf\{x,y\}$.
\item Every nonempty chain in $X$ has a supremum in $X$.
\end{enumerate}
\end{defn}

\begin{defn}\label{defn_segment}
Let $X$ be a rooted tree.
For $x\le y$, write $[x,y]:=\{z\in X\mid x\le z\le y\}$.
For arbitrary $x,y\in X$, write
\[
[x,y]:=[x\wedge y,x]\cup[x\wedge y,y],
\]
which is called the \textit{segment} between $x$ and $y$.
\end{defn}

\begin{defn}\label{defn_tang_vec}
Let $X$ be a rooted tree and let $p \in X$.
For $x,y\in X\setminus\{p\}$, write $x \sim_p y$ if $p \not\in [x,y]$. 
Then it gives an equivalence relation on $X\setminus\{p\}$.
Each equivalence class is called a \textit{tangent vector} at $p$.
For $x \in X \setminus \{p\}$, let $\overrightarrow{px}$ denote 
the tangent vector at $p$ determined by $x$,
and let $U(\overrightarrow{px})$ denote the collection of equivalent elements to $x$.
\end{defn}

\begin{defn}\label{defn_tree_top}
Let $X$ be a rooted tree.
The \textit{tree topology} of $X$ is the topology generated by 
$U(\overrightarrow{xy})$ for all $x,y \in X$ with $x \neq y$.
Note that it is called the weak topology in \cite[\S2.1.1]{Jon15}.
\end{defn}

\begin{defn}\label{defn_tree_param}
Let $X$ be a rooted tree with the root $o \in X$.
An \textit{order-preserving parametrization} of $X$ is a map
$\alpha:X\to[-\infty,\infty]$ such that, for every $x\in X$,
the restriction
\[
\alpha|_{[o,x]}:[o,x]\longrightarrow[\alpha(o),\alpha(x)]
\]
is an order isomorphism (cf.~\cite[\S2.3]{Jon15}).
\end{defn}

\begin{defn}\label{defn_metric_tree}
A \textit{metric rooted tree} is a rooted tree $X$ with a map $d: X \times X \to [0,\infty)$ satisfying the following conditions.
\begin{enumerate}[label=\rm{(\arabic*)}]
\item
$d(x,y)=d(y,x)$ for any $x,y \in X$.
\item
$d(x,y)=0$ if and only if $x=y$ for any $x,y \in X$.
\item
$d(x,y)=d(x,z)+d(z,y)$ for any $x,y \in X$ and $z \in [x,y]$.
\item
Let $x,y \in X$.
Then the map $[x,y] \ni z \mapsto d(x,z) \in [0,d(x,y)]$ is bijective.
\end{enumerate}
\end{defn}

\begin{defn}\label{defn_subtree}
Let $X$ be a rooted tree with the root $o \in X$.
A \textit{rooted subtree} of $X$ is a closed subset $Y \subseteq X$ 
such that $o \in Y$, and $[o,y] \subseteq Y$ for every $y \in Y$.
Then $Y$ is a rooted tree for the restriction of the order on $X$.
\end{defn}

\begin{defn}\label{defn_tree_embedding}
A map $\iota: Y \to X$ of rooted trees is an \textit{embedding} 
if $\iota$ is an order isomorphism onto its image and sends the root of $Y$ to that of $X$.
\end{defn}

\begin{prop}[cf.~{\cite[2.1.2]{Jon15}}]\label{prop_retraction}
Let $X$ be a rooted tree with the root $o \in X$ and let $Y \subseteq X$ be a rooted subtree.
Then there exists a unique continuous map $\rho_Y: X \to Y$ such that 
\[
Y\cap[o,x]=[o,\rho_Y(x)] \quad (x \in X).
\]
The map $\rho_Y$ is called the \textit{retraction} of $X$ to $Y$.
\end{prop}

\begin{defn}\label{defn_fin_tree}
For a rooted tree, an \textit{end} means a maximal element.
A \textit{finite rooted tree} is a rooted tree with finitely many ends.
\end{defn}

The following fact is important for our purpose.

\begin{prop}[{\cite[2.2.2]{Jon15}}]\label{prop_projlimtree}
Let $(X_\alpha)_{\alpha\in A}$ be a directed system of finite metric rooted trees 
with isometric embeddings $\iota_{\beta \alpha}: X_\alpha \to X_\beta$ for $\alpha \le \beta$, and let
$\rho_{\alpha\beta}:X_\beta\to X_\alpha$ be the associated retractions.
Then the projective limit
\[
X:=\varprojlim_{\alpha\in A}X_\alpha
\]
is a rooted tree for the coordinatewise order. 
Its tree topology
coincides with the inverse-limit topology, 
and $X$ is compact Hausdorff in this topology. 
Each $X_\alpha$ embeds canonically in $X$ as a rooted subtree, 
and the projection $X\to X_\alpha$ is the corresponding retraction.
\end{prop}

\section{Valuative tree}

From now on, we investigate the structure of the valuative tree $\cV_R$.
In this section, we construct the universal dual graph $\Delta_R$ and 
construct a homeomorphism $e: \cV_R \to \Delta_R$ which is an order isomorphism.
This implies that $\cV_R$ has a rooted tree structure 
and its topology coincides with the tree topology.

\begin{defn}\label{defn_o}
Set $o:=\ord_{R}$, which is the minimum of $\cV_R$.
\end{defn}

\begin{defn}\label{defn_divval}
For $A \in \Omega_R$, set 
\[
b_A:=\ord_A(\fm_R),\quad v_A:=\frac{\ord_A}{b_A} \in \cV_R.
\]
A positive multiple of such a valuation is called a \textit{divisorial valuation}.
\end{defn}

\begin{defn}\label{defn_curveval}
For $\xi \in \cG_R^{\irr}$, set 
\[
v_\xi:=\frac{m_\xi}{o(\xi)} \in \cV_R.
\]
A positive multiple of such a valuation is called a \textit{curve valuation}.
\end{defn}

\begin{defn}\label{defn_Quad_v}
For $v \in \widehat{\cV}_R$, set 
\[
\Quad(v):=\{A \in \Omega_R \mid A=R_i^v \mbox{ for some $i \in \bN$}\}
\]
and
\[
\lambda(v):=\sup\{i \in \bN \mid R_i^v \in \Omega_R\} \in \bN \cup \{\infty\}.
\]
\end{defn}

\begin{prop}\label{prop_valtreecpt}
$\cV_R$ is a compact Hausdorff space.
\end{prop}

\begin{proof}
This is because $\cV_R$ is embedded into $[0,\infty]^R$ as a closed subset 
by the map $v \mapsto (v(f))_{f \in R}$.
\end{proof}

\begin{defn}\label{def_eig_centerneighborhood}
For $A\in\Omega_R$, set
\[
\widehat{U}(A):=\{v\in \widehat{\cV}_R \mid A\in\Quad(v)\},\quad
U(A):=\{v\in\cV_R \mid A\in\Quad(v)\}.
\]
\end{defn}

\subsection{Monomial valuations}

\begin{prop}[{\cite[Lemma 7]{Gra07}}]\label{prop_monoexpansion}
Let $A \in \Omega_R$ and let $x,y$ be a regular system of parameters of $A$.
For any $f \in A \setminus \{0\}$,
there exists a unique finite set of monomials $\{M_i\}_i$ in $x,y$ such that  
$M_i \nmid M_j$ for any distinct $i,j$, and 
\[f=\sum_i a_i M_i\]
for some $a_{i} \in A^\times$.
\end{prop}

\begin{defn}\label{defn_polyext}
Let $A \in \Omega_R$ and let $x,y$ be a regular system of parameters of $A$.
For $f \in A \setminus \{0\}$, the representation $f=\sum_i a_i M_i$ as in \Cref{prop_monoexpansion} is called 
a \textit{polynomial expansion} of $f$ in $x,y$.
\end{defn}

\begin{defn}\label{defn_monoval}
Let $A \in \Omega_R$ and let $x,y$ be a regular system of parameters
of $A$, and let $\alpha,\beta>0$. 
For $f \in A \setminus \{0\}$, let 
\[
f=\sum_i  a_i x^{m_i}y^{n_i}
\]
be a polynomial expansion of $f$ in $x,y$.
Set 
\[
\mono_A[x,y;\alpha,\beta](f)
:=\min_{i}(m_i\alpha+n_i\beta).
\]
By \cite[Lemma 8]{Gra07}, this defines a centered real valuation
of $A$, 
called a \textit{monomial valuation} in $x,y$ at $A$.
\end{defn}

\begin{defn}\label{defn_qmonoval}
A valuation $v \in \widehat{\cV}_R$ is called a \textit{quasimonomial valuation} 
if $v$ is a monomial valuation at a point $A \in \Omega_R$.
It is called an \textit{irrational valuation} if it is quasimonomial but not divisorial.
\end{defn}

\begin{rmk}\label{rmk_qmonoval}
For $A \in \Omega_R$, a regular system of parameters $x,y$ of $A$ and $\alpha>0$,
we have $\mono_A[x,y;\alpha,\alpha]=\alpha \ord_A$.
So divisorial valuations are quasimonomial.
\end{rmk}

\begin{defn}\label{defn_satptmono}
Let $A,B \in \Omega_R$ with $A \leftrightarrow B$.
Set $C:=\sat(A,B)$.
By \Cref{prop_twoprox},
there exists a regular system of parameters $x,y$ of $C$ such that 
$E_A^C=xC$, $E_B^C=yC$.
For $\alpha,\beta >0$, set 
\[
\mono[A,B;\alpha,\beta]:=\mono_C[x,y;\alpha,\beta].
\]
Clearly it is independent of the choice of $x,y$.
\end{defn}

\begin{prop}\label{prop_monoquadtr}
Let $A,B \in \Omega_R$ with $A \leftrightarrow B$, let $C:=\sat(A,B)$,
and let $\alpha > \beta>0$.
Then 
\[
\mono[A,B;\alpha,\beta]=\mono[A,C;\alpha-\beta,\beta].
\]
\end{prop}

\begin{proof}
Set $v:=\mono[A,B;\alpha,\beta]$, $v':=\mono[A,C;\alpha-\beta,\beta]$.
Take a regular system of parameters $x,y$ of $C$ such that $E_A^C=xC$ and $E_B^C=yC$.
Then $v=\mono_C[x,y;\alpha,\beta]$.

Set $C':=Q_v(C)$ and $z:=x/y$.
Then $C'=C[z]_{(z,y)}$ and $z,y$ is a regular system of parameters of $C'$.
Since $E_A^C=xC$ and
$\ord_A(y)=0$, we have $C'\subseteq\cO_{\ord_A}$.
Then $A \prec C'$ and so $C'=\sat(A,C)$.
By \Cref{prop_quadtrprox}, $E_C^{C'}=yC'$.
Moreover, \Cref{prop_transofexceptional} gives $E_A^{C'}=zC'$.
Consequently, $v'=\mono_{C'}[z,y;\alpha-\beta,\beta]$.

Take any $f\in C\setminus\{0\}$.
Let 
\[
f=\sum_i a_i x^{m_i}y^{n_i} \quad (a_i\in C^\times)
\]
be a polynomial expansion of $f$ in $x,y$.
Since $x=zy$, we have
\[
f=\sum_i a_i z^{m_i}y^{m_i+n_i}.
\]
The monomials on the right-hand side are distinct and $a_i\in C'^\times$.
So 
\[
v'(f)
=\min_i\bigl(m_i(\alpha-\beta)+(m_i+n_i)\beta\bigr)
=\min_i(m_i\alpha+n_i\beta)
=v(f).
\]
Hence $v=v'$.
\end{proof}

\subsection{The universal dual graph}

\begin{defn}\label{defn_cluster}
A \textit{cluster} is a subset $\cC \subseteq \Omega_R$ 
satisfying the following two conditions.
\begin{enumerate}[label=\rm{(\arabic*)}]
\item
$R \in \cC$.
\item
For any $A \in \cC$ and any $B \in \Omega_R$ such that $B \subseteq A$,
we have $B \in \cC$.
\end{enumerate}
A cluster which is a finite set is called a \textit{finite cluster}.
A  cluster $\cC$ with a map $\omega: \cC \to \bR$ is called a \textit{weighted cluster}.
\end{defn}

For example, $\Quad(A)$ for $A \in \Omega_R$ and $\Quad(v)$ for $v \in \widehat{\cV}_R$ are clusters.

\begin{defn}\label{defn_adj_in_cluster}
Let $\cC$ be a finite cluster.
Write $A \leftrightarrow_\cC B$ if $A \leftrightarrow B$ and $\sat(A,B) \not\in \cC$.
\end{defn}

\begin{prop}\label{prop_proxedge}
Let $A,B \in \Omega_R$.
The following are equivalent.
\begin{enumerate}[label=\rm{(\roman*)}]
\item
$A \leftrightarrow B$.
\item
$A \leftrightarrow_\cC B$ for some finite cluster $\cC$.
\end{enumerate}
\end{prop}

\begin{proof}
(i) $\Rightarrow$ (ii): 
We may assume that $A \prec B$.
Set $\cC:=\Quad(B)$,
then $A,B \in \cC$ and $\sat(A,B) \not\in \cC$.
So $A \leftrightarrow_\cC B$.

(ii) $\Rightarrow$ (i) is obvious.
\end{proof}

\begin{prop}\label{prop_totaltransform_m}
Let $A \in \Omega_R \setminus \{R\}$.
Then
\[
\fm_R A
=\prod_{X \prec A}(E_X^A)^{b_{X}},\quad 
b_A=\sum_{X \prec A}b_X.
\]
\end{prop}

\begin{proof}
Let $(A_i)_{i=0}^n$ be the quadratic sequence from $R$ to $A$.
For $i \in \llbracket 1,n\rrbracket$,
set 
\[
P_i:=\{j \in \llbracket 0,i-1 \rrbracket \mid A_j \prec A_i\}.
\]
We prove by induction on $i \in \llbracket 1,n \rrbracket$ that 
\[\fm_R A_i
=\prod_{j \in P_i}
(E_{A_j}^{A_i})^{b_{A_j}},\quad 
b_{A_i}
=\sum_{j \in P_i}b_{A_j}.
\]

For $i=1$, \Cref{prop_quadtrprox} implies that 
$P_1=\{0\}$ and $\fm_R A_1=E_R^{A_1}$.
Moreover $E_R^{A_1}$ is generated by a regular parameter of $A_1$ (cf.~\Cref{prop_exccurvereg}),
so we have
\[
b_{A_1}=\ord_{A_1}(\fm_R)=\ord_{A_1}(E_R^{A_1})=1=b_R.
\]
Thus the assertion holds.

Assume that $i>1$ and that the assertion holds for $i-1$.
Let $z$ be an exceptional parameter of $A_i$, then 
$zA_i=\fm_{A_{i-1}}A_i=E_{A_{i-1}}^{A_i}$ by \Cref{prop_quadtrprox}.
For $j\in P_{i-1}$, \Cref{prop_exccurvereg} implies that 
$E_{A_j}^{A_{i-1}}=x_jA_{i-1}$ for some regular parameter $x_j$ of $A_{i-1}$.
By \Cref{lem_proxcriterion},
$A_j \prec A_i$ if and only if $x_j/z\in\fm_{A_i}$.
Moreover, if $A_j \prec A_i$, then $E_{A_j}^{A_i}=(x_j/z)A_i$.
Hence
\[
x_jA_i
=
\begin{cases}
zE_{A_j}^{A_i} &\text{if } A_j \prec A_i \\
zA_i &\text{if } A_j \not\prec A_i
\end{cases} \quad 
(j \in P_{i-1}).
\]
By the induction hypothesis,
\[
\fm_RA_{i-1}
=
\prod_{j\in P_{i-1}} (E_{A_j}^{A_{i-1}})^{b_{A_j}}
=\prod_{j\in P_{i-1}} (x_jA_{i-1})^{b_{A_j}}.
\]
We compute 
\[
\begin{aligned}
\fm_RA_i
&=(\fm_R A_{i-1})A_i \\
&=\prod_{j\in P_{i-1}} (x_jA_{i})^{b_{A_j}} \\
&=(zA_i)^{\sum_{j \in P_{i-1}}b_{A_j}}\prod_{j \in P_{i-1} \cap P_i}(E_{A_j}^{A_i})^{b_{A_j}} \\
&=(E_{A_{i-1}}^{A_i})^{b_{A_{i-1}}}\prod_{j \in P_{i-1} \cap P_i}(E_{A_j}^{A_i})^{b_{A_j}} \\
&=\prod_{j \in P_i}(E_{A_j}^{A_i})^{b_{A_j}}.
\end{aligned}
\]
Taking $\ord_{A_{i}}$ of both sides and using \Cref{prop_exccurvereg},
we obtain
\[
b_{A_{i}}
=
\sum_{j\in P_{i}}b_{A_j}. 
\qedhere
\]
\end{proof}

\begin{defn}\label{defn_dual_graph}
Let $\cC$ be a finite cluster.
\begin{enumerate}[label=\rm{(\arabic*)}]
\item
Set
\[
\bR\Omega_R:=\bigoplus_{A\in\Omega_R}\bR A.
\]
Let $\bR\cC \subseteq \bR\Omega_R$ be the vector subspace generated by $\cC$.
\item
For distinct $A,B\in\Omega_R$, define subsets of $\bR\Omega_R$: 
\[
\widehat{\Delta}_{AB}:=\{sA+tB\mid s,t\ge 0,\ s+t>0\},\quad
\Delta_{AB}:=\{sA+tB\mid s,t\ge0,\ s+t=1\}.
\]
\item
For a finite cluster $\cC$, define subsets of $\bR\cC$: 
\[
\widehat{\Delta}_\cC
:=\bigcup_{A \in \cC} \bR_+ A \cup \bigcup_{\substack{A,B\in\cC\\A\leftrightarrow_\cC B}}
\widehat{\Delta}_{AB},\quad
\Delta_\cC
:=\cC \cup \bigcup_{\substack{A,B\in\cC\\A\leftrightarrow_\cC B}}
\Delta_{AB},
\]
which are equipped with the subspace topologies.
We call $\widehat{\Delta}_\cC$ and $\Delta_\cC$ the
\textit{dual fan} and the \textit{dual graph} of $\cC$, respectively.
\end{enumerate}
\end{defn}

\begin{defn}\label{defn_proj_maps}
Let $\cC,\cC'$ be finite clusters with $\cC\subseteq\cC'$.
Define an $\bR$-linear map
\[
\rho_{\cC\cC'}:\bR\cC' \to \bR\cC
\]
recursively as follows.
Assume $\cC'=\cC\sqcup\{A\}$.
Define $\rho_{\cC \cC'}$ by 
\[
\rho_{\cC\cC'}(b_X X):=b_XX \quad (X \in \cC),\quad 
\rho_{\cC\cC'}(b_AA):=\sum_{X \prec A}b_XX.
\]
For a general inclusion $\cC\subseteq\cC'$, define the maps
by composing the corresponding maps for successive one-point extensions.
\end{defn}

\begin{defn}\label{defn_inj_maps}
Let $\cC,\cC'$ be finite clusters with $\cC\subseteq\cC'$.
Define a continuous map
\[
\iota_{\cC'\cC}:\widehat{\Delta}_\cC \to\widehat{\Delta}_{\cC'}
\]
recursively as follows. 
Assume $\cC'=\cC\sqcup\{A\}$.
\begin{itemize}
\item
If $A$ is free, let $\iota_{\cC'\cC}$ be the inclusion map.
\item
If $A$ is satellite with $\Prox(A)=\{B,C\}$, 
let $\iota_{\cC'\cC}$ be the identity on
$\widehat{\Delta}_{XY}$ whenever $\{X,Y\}\ne\{B,C\}$, and define 
$\iota_{\cC'\cC}|_{\widehat{\Delta}_{BC}}$ by 
\[
\iota_{\cC'\cC}(sb_BB+tb_CC)=
\begin{cases}
\left(s-t\right)b_BB+tb_AA
&\text{if }s \ge t,\\
sb_AA+\left(t-s\right)b_CC
&\text{if }s<t.
\end{cases}
\]
\end{itemize}
For a general inclusion $\cC\subseteq\cC'$, define the maps
by composing the corresponding maps for successive one-point extensions.
\end{defn}

\begin{rmk}\label{rmk_satellite_inj_map}
In the satellite case above, 
set
\[
M:=\frac{b_B}{b_B+b_C}B+\frac{b_C}{b_B+b_C}C \in \Delta_{BC}.
\]
Then we have
\[
\iota_{\cC'\cC}(sB+tM)=sB+tA,\quad
\iota_{\cC'\cC}(sM+tC)=sA+tC
\]
for $s,t \ge 0$ with $s+t=1$.
\end{rmk}

\begin{lem}\label{lem_riota}
Let $\cC,\cC'$ be finite clusters with $\cC \subseteq \cC'$.
Then we have 
\[
\rho_{\cC \cC'}(\widehat{\Delta}_{\cC'})=\widehat{\Delta}_{\cC},\quad 
\rho_{\cC \cC'}(\Delta_{\cC'})=\Delta_{\cC},\quad
\iota_{\cC' \cC}(\widehat{\Delta}_{\cC}) \subseteq \widehat{\Delta}_{\cC'},\quad 
\iota_{\cC' \cC}(\Delta_{\cC}) \subseteq \Delta_{\cC'},
\]
and $\rho_{\cC \cC'} \circ \iota_{\cC' \cC}=\id_{\widehat{\Delta}_{\cC}}$.
\end{lem}

\begin{proof}
This is clear by definition.
\end{proof}

\begin{defn}\label{defn_univ_dual_graph}
We set
\[\Delta_R:=\varprojlim_{\cC}\Delta_\cC,\quad 
\Delta^\circ_R:=\varinjlim_{\cC}\Delta_\cC,\quad 
\widehat{\Delta}_R:=\varprojlim_{\cC}\widehat{\Delta}_\cC,\quad 
\widehat{\Delta}^\circ_R:=\varinjlim_{\cC}\widehat{\Delta}_\cC,
\]
where $\cC$ takes all finite clusters.
We call $\Delta_R$ the \textit{universal dual graph} of $R$.

Equip $\widehat{\Delta}_R$ and $\Delta_R$ with the inverse-limit topologies.
We have natural injections $\widehat{\Delta}^\circ_R \hookrightarrow \widehat{\Delta}_R$ 
and $\Delta^\circ_R \hookrightarrow \Delta_R$.
\end{defn}

\subsection{Mapping $\widehat{\cV}_R$ to $\widehat{\Delta}_R$}

First, we construct a continuous map $e: \widehat{\cV}_R \to \widehat{\Delta}_R$.

\begin{defn}\label{defn_weight}
Let  $v \in \widehat{\cV}_R$ and let $A \in \Omega_R$.
Set 
\[
\omega_A(v):=
\begin{cases}
v(\fm_A)  &\mbox{if $A \in \Quad(v)$,} \\
0  &\mbox{otherwise.}
\end{cases}
\]
We call $\omega_A(v)$ the \textit{weight} of $v$ at $A$.
We regard $\Quad(v)$ as a weighted cluster 
by the map $A \mapsto \omega_A(v)$.
We also write
\[
\omega_i^v:=\omega_{R_i^v}(v) \quad (i \in \bN_{\le \lambda(v)}).
\]
\end{defn}

\begin{defn}\label{defn_eval_map}
Let $\cC$ be a finite cluster.
\begin{enumerate}[label=\rm{(\arabic*)}]
\item
For $A \in \cC$ and $v \in \widehat{\cV}_R$, set 
\[\vep_A^\cC(v):=\omega_A(v)-\sum_{\substack{X \in \cC \\ A \prec X}}\omega_X(v).\]
\item
Define $e_\cC: \widehat{\cV}_R \to \bR\cC$ by 
\[e_\cC(v):=\sum_{A \in \cC}\vep_A^\cC(v)b_A A.\]
\end{enumerate}
\end{defn}

\begin{rmk}\label{rmk_eval_map}
Clearly $\vep_A^\cC(v)=0$ for every $A \in \cC \setminus \Quad(v)$.
\end{rmk}

\begin{prop}\label{prop_bvepfml}
Let $\cC$ be a finite cluster and let $v \in \widehat{\cV}_R$.
Then we have 
\[
\sum_{A\in\cC}
b_A\vep_A^\cC(v)
=
\omega_{R}(v).
\]
\end{prop}

\begin{proof}
We compute 
\begin{align*}
\sum_{A\in\cC}b_A\vep_A^\cC(v)
&=
\sum_{A\in\cC}b_A\omega_A(v)
-\sum_{A\in\cC}b_A\sum_{\substack{B\in\cC\\A \prec B}}\omega_{B}(v)\\
&=
\omega_{R}(v)
+\sum_{B\in\cC\setminus\{R\}}\left(b_B-\sum_{\substack{A\in\cC\\A \prec B}}b_A\right)\omega_{B}(v) \\
&\overset{\text{\ref{prop_totaltransform_m}}}{=}
\omega_{R}(v)
+\sum_{B\in\cC\setminus\{R\}}0 \cdot \omega_{B}(v) \\
&=\omega_{R}(v). \qedhere
\end{align*}
\end{proof}

\begin{lem}\label{lem_proxvalue}
Let $v\in\widehat{\cV}_R$ and let $A,B\in\Quad(v)$ with $A \prec B$.
Then
\[
v(E_A^B)
=\omega_A(v)-\sum_{A \subset X \subset B}\omega_X(v).
\]
\end{lem}

\begin{proof}
Let us show the  assertion by induction on the length of 
the quadratic sequence from $A$ to $B$.

Assume first that $A \prec_q B$.
Let $x \in A$ be an exceptional parameter of $B$.
By \Cref{prop_quadtrprox}, we have $v(E_A^B)=v(x)=\omega_A(v)$,
which proves the assertion in this case.

Next, assume that the quadratic sequence from $A$ to $B$
has length greater than one.
Set $C:=B^-$ with $x \in C$ an exceptional parameter of $B$.
By \Cref{prop_proxbelow}, we have $A\prec C$.
Write $E_A^C=yC$ with $y$ a regular parameter of $C$.
By the induction hypothesis,
\[
v(y)
=v(E_A^C)
=\omega_{A}(v)-\sum_{A \subset X \subset C}\omega_{X}(v).
\]
By \Cref{prop_transofexceptional}, we have $E_A^B=(E_A^C)^B=(y/x)B$.
So 
\begin{align*}
v(E_A^B)
&=v(y/x)\\
&=v(y)-\omega_{C}(v)\\
&=\omega_{A}(v)-\sum_{A \subset X \subset B}\omega_{X}(v). \qedhere
\end{align*}
\end{proof}

\begin{prop}\label{prop_epssupport}
Let $\cC$ be a finite cluster, let $v\in\widehat{\cV}_R$,
and let $M$ be the maximal element of $\cC \cap \Quad(v)$.
\begin{enumerate}[label=\rm{(\arabic*)}]
\item
$\vep_A^\cC(v)\ge 0$ for any $A\in\cC$.
\item
$\vep_M^\cC(v)=\omega_{M}(v)>0$.
\item
Assume that $\Quad(v)\not\subseteq\cC$.
Set $M^+:=Q_v(M)$.
For any $A\in\cC$, $\vep_A^\cC(v)>0$ if and only if $A \prec M^+$.
\item
Assume that $\Quad(v)\subseteq\cC$.
Then $\vep_A^\cC(v)=0$ 
for any $A \in \cC \setminus \{M\}$.
\end{enumerate}
\end{prop}

\begin{proof}
Set $\cC_0:=\cC\cap\Quad(v)$.
Then  $\vep_A^\cC(v)=0$ for every $A\in\cC\setminus\cC_0$ (cf.~\Cref{rmk_eval_map}).
Moreover, $\vep_M^\cC(v)=\omega_{M}(v)>0$ by definition.
Thus it is enough to consider $\vep^\cC_A(v)$ for each $A\in\cC_0 \setminus \{M\}$.

Fix $A\in\cC_0\setminus\{M\}$.
Set
\[
B:=\max\{X\in\cC_0\mid A\prec X\}.
\]
By \Cref{prop_proxbelow},
we have 
\[
\vep_A^\cC(v)
=
\omega_{A}(v)-\sum_{A \subset X \subseteq B}\omega_{X}(v).
\]
Write $E_A^B=xB$ for some regular parameter $x$ of $B$.
By \Cref{lem_proxvalue},
\[
v(x)
=
\omega_{A}(v)-\sum_{A \subset X \subset B}\omega_{X}(v).
\]
Consequently,
\[
\vep_A^\cC(v)=v(x)-\omega_{B}(v).
\tag{$*$}
\]

First, assume that $B$ is the maximal element of $\Quad(v)$.
Then $B=M$, $\Quad(v) \subseteq \cC$.
So we may write $v=a\ord_M$ for some $a>0$.
Now $x$ is a regular parameter of $M$, so $v(x)=\omega_{M}(v)=a$.
Then ($*$) reduces to 
\[
\vep_A^\cC(v)
=v(x)-\omega_{M}(v)=0.
\]
In what follows, assume that $B$ is not the maximal element of $\Quad(v)$.

Set $B^+:=Q_v(B)$ and take an exceptional parameter $y$ of $B^+$.
Then $v(y)=\omega_{B}(v)$ and $x/y\in B^+$.
Hence ($*$) reduces to 
\[
\vep_A^\cC(v)=v(x/y)\ge 0.
\]
Moreover, $(E_A^B)^{B^+}$ is generated by $x/y$.
So, by \Cref{lem_proxcriterion},
$\vep_A^\cC(v)>0$ if and only if $A \prec B^+$.

Assume that $\Quad(v) \not\subseteq \cC$ and $B \subset M$.
Then $B^+\in\cC_0$.
By the maximality of $B$, we have
$A\not\prec B^+$ and so  $\vep_A^\cC(v)=0$.
Furthermore, $A\not\prec M^+$ by \Cref{prop_proxbelow}.

Assume next that $\Quad(v)\not\subseteq\cC$ and $B=M$.
Then $B^+=M^+$.
So $\vep_A^\cC(v)>0$ if and only if $A\prec M^+$.

Finally, assume that $\Quad(v)\subseteq\cC$.
We may write $v=a\ord_M$ for some $a>0$.
Now $B \subset M$, so $B^+\in \cC_0$ with $A \not\prec B^+$.
Hence $\vep_A^\cC(v)=0$.
\end{proof}

\begin{prop}\label{prop_imageofe_cC}
$e_\cC(\widehat{\cV}_R) \subseteq \widehat{\Delta}_\cC$ and $e_\cC(\cV_R) \subseteq \Delta_\cC$ for any finite cluster $\cC$.
\end{prop}

\begin{proof}
Take $v\in\widehat{\cV}_R$ and let $M$ be the maximal element of
$\cC\cap\Quad(v)$.
Assume first that $\Quad(v)\subseteq\cC$.
Then $e_\cC(v)=\omega_M(v)b_MM\in\widehat{\Delta}_\cC$ by \Cref{prop_epssupport}.

Next, assume $\Quad(v)\not\subseteq\cC$ and set $M^+:=Q_v(M)$.
By \Cref{prop_epssupport}, 
$\vep_A^\cC(v)>0$ if and only if $A\prec M^+$ for any $A \in \cC$.
If $M^+$ is free, then $\Prox(M^+)=\{M\}$, so
$e_\cC(v)\in\widehat{\Delta}_\cC$.
If $M^+$ is satellite, write
$\Prox(M^+)=\{A,M\}$.
Now $A\leftrightarrow_\cC M$ and so $e_\cC(v) \in \widehat{\Delta}_\cC$.
Thus $e_\cC(\widehat{\cV}_R)\subseteq\widehat{\Delta}_\cC$.

Finally, if $v\in\cV_R$, \Cref{prop_bvepfml} gives 
$\sum_{A\in\cC}b_A\vep_A^\cC(v)=\omega_{R}(v)=1$.
Therefore $e_\cC(v)\in\Delta_\cC$.
\end{proof}

\begin{prop}\label{prop_morphtoinvsys}
For finite clusters $\cC, \cC'$ with $\cC \subseteq \cC'$,
we have $\rho_{\cC \cC'} \circ e_{\cC'}=e_\cC$.
\end{prop}

\begin{proof}
We may assume that $\cC'=\cC\sqcup\{A\}$.
Fix $v\in\widehat\cV_R$.
Since $A$ is maximal in $\cC'$, we have $\vep_A^{\cC'}(v)=\omega_{A}(v)$.
For $X,Y \in\Omega_R$, set $\chi(X,Y):=1$ if $X \prec Y$ 
and $\chi(X,Y):=0$ otherwise.
Then we have 
\begin{align*}
\rho_{\cC\cC'}(e_{\cC'}(v))
&=\sum_{X\in\cC}\vep_X^{\cC'}(v)b_XX+\omega_{A}(v)b_A\rho_{\cC\cC'}(A)\\
&=\sum_{X\in\cC}\left(\vep_X^{\cC'}(v)+\chi(X,A)\omega_{A}(v)\right)b_XX \\
&=\sum_{X\in\cC}\vep_X^{\cC}(v)b_XX =e_\cC(v).\qedhere
\end{align*}
\end{proof}

\begin{lem}\label{lem_eval_conti}
For any $A \in \Omega_R$ and $f \in A$,
the evaluation map
\[
\widehat{U}(A) \ni v\mapsto v(f) \in [0,\infty]
\]
is continuous.
\end{lem}

\begin{proof}
We prove the assertion by induction on the length of $\Quad(A)$.
If $A=R$, then the assertion is obvious.
So assume that $R \subset A$ and the assertion holds for $A^-$.
Let $x$ be an exceptional parameter of $A$.
For any $f \in A \setminus \{0\}$, we may write 
\[
f=\frac{a/x^n}{b/x^n},\quad n \in \bN,\quad a,b \in A^-,\quad b/x^n \in A^\times.
\]
Fix $v \in \widehat{U}(A)$, then we have $v(b/x^n)=0$ and $v(x)<\infty$,
and hence $v(b)=nv(x)<\infty$.
So $v(f)=v(a)-v(b)$.
By the induction hypothesis, $v \mapsto v(a)$ and $v \mapsto v(b)$ are continuous on $\widehat{U}(A^-)$.
Moreover, $\widehat{U}(A) \subseteq \widehat{U}(A^-)$.
So the assertion holds for $A$, which completes the induction.
\end{proof}

\begin{lem}\label{lem_omega_conti}
For any $A \in \Omega_R$, 
the map $\omega_A: \widehat{\cV}_R \to [0,\infty)$ is continuous.
\end{lem}

\begin{proof}
We prove the assertion by induction on the length of $\Quad(A)$.
For $A=R$, choosing a regular system of parameters
$x,y$ of $R$, we have $\omega_R(v)=\min\{v(x),v(y)\}$.
So the assertion holds.

Assume that $R \subset A$ and $\omega_{A^-}$ is continuous.
Choose a regular system of parameters $x,y$ of $A^-$
such that
\[
A=S_\fp,\quad
S=A^-[t],\quad t=y/x,\quad
\fp=(x,P(t)),
\]
where $P\in A^-[T]$ is monic and its reduction
$\overline P\in\kappa_{A^-}[T]$ is irreducible (cf.~\Cref{prop_quadtrpresreg}).
Set $l:=\deg P$ and $F:=x^lP(t)\in A^-$.

We claim that 
\[
\omega_A(v)
=
\min\bigl\{
v(x),
\max\{0,v(F)-lv(x)\}
\bigr\} \quad (v \in \widehat{U}(A^-)).
\tag{$*$}
\]
Assume first that $v(x)\le v(y)$.
Then $v(x)=\omega_{A^-}(v)<\infty$ and $v$ is non-negative on $S$.
If $A \in \Quad(v)$, then
\[
\omega_A(v)
=
\min\{v(x),v(P(t))\}
=
\min\{v(x),v(F)-lv(x)\}.
\]
Otherwise, $v(P(t))=0$ and both sides of $(*)$
are zero.

Assume next that $v(x)>v(y)$.
Then $A\notin\Quad(v)$.
Moreover, we have $v(F)=lv(y)<lv(x)$.
So both sides of $(*)$ are zero.
Thus ($*$) holds in any case.

By the induction hypothesis, 
$\widehat U(A^-)=\{v \in \widehat{\cV}_R \mid \omega_{A^-}(v)>0\}$ is open.
Moreover, $(*)$ and \Cref{lem_eval_conti} show that 
$\omega_A$ is continuous on $\widehat U(A^-)$.
Furthermore, $0\le\omega_A\le\omega_{A^-}$ and so 
$\omega_A=0$ outside $\widehat U(A^-)$.
Hence $\omega_A$ is continuous also at every point
outside $\widehat U(A^-)$.
This completes the induction.
\end{proof}

\begin{prop}\label{prop_eC_continuity}
For every finite cluster $\cC$, $e_\cC$ is continuous.
\end{prop}

\begin{proof}
By \Cref{lem_omega_conti}, $\vep_A^\cC$ is continuous for every $A \in \cC$.
Hence $e_\cC$ is also continuous.
\end{proof}

\begin{defn}\label{defn_univ_eval_map}
Due to \Cref{prop_imageofe_cC} and \Cref{prop_morphtoinvsys},
the continuous maps 
\[
\{e_\cC: \widehat{\cV}_R \to \widehat{\Delta}_\cC\}_\cC
\]
induce a continuous map
\[e: \widehat{\cV}_R \to \widehat{\Delta}_R\]
such that $e(\cV_R) \subseteq \Delta_R$.
By construction,
we have $e(tv)=te(v)$ for any $v \in \widehat{\cV}_R$ and $t>0$.
\end{defn}

\subsection{Mapping $\widehat{\Delta}_R^\circ$ to $\widehat{\cV}_R$}

Next, we construct a continuous map $i: \widehat{\Delta}_R^\circ \to \widehat{\cV}_R$.

\begin{defn}\label{defn_emb_map}
Let $\cC$ be a finite cluster.
Define $i_\cC:\widehat{\Delta}_\cC \to \widehat{\cV}_R$
as follows.
\begin{itemize}
\item
For $A\in\cC$ and $s>0$, set
\[
i_\cC(sb_AA):=s\ord_A.
\]
\item
For distinct $A,B\in\cC$ with $A\leftrightarrow_\cC B$ and $s,t>0$, set
\[
i_\cC(sb_AA+tb_BB):=
\mono\left[A,B;s,t\right].
\]
\end{itemize}
Set $\widehat{\cV}_\cC:=i_\cC(\widehat{\Delta}_\cC)$, 
$\cV_\cC:=i_\cC(\Delta_\cC)$.
\end{defn}

\begin{prop}\label{prop_ei=id}
$e_\cC \circ i_\cC=\id_{\widehat{\Delta}_\cC}$ for any finite cluster $\cC$.
\end{prop}

\begin{proof}
Take $\xi\in\widehat{\Delta}_\cC$ and set $v:=i_\cC(\xi)$.
First, assume $\xi=ab_A A$ for some $A\in\cC$ and $a>0$.
Then $v=a\ord_A$.
Since $\cC$ is a cluster and $A$ is the maximal element of
$\Quad(\ord_A)$, \Cref{prop_epssupport} gives
\[
e_\cC(i_\cC(\xi))=e_\cC(a\ord_A)=ab_AA=\xi.
\]

Next, assume $\xi=ab_AA+bb_BB$ for distinct $A,B\in\cC$ with $A \leftrightarrow_\cC B$ and $a,b>0$.
We may assume that $A\prec B$.
Set
\[
v:=i_\cC(\xi)=\mono[A,B;a,b],\quad C:=\sat(A,B).
\]
Write $E_A^B=zB$ and $C=B[z/t]_{(t,z/t)}$.
Then we have $v(z)=a+b$ and $v(t)=b$.
Now $C\in\Quad(v)$ but $C\notin\cC$, 
and $B$ is the maximal element of $\cC\cap\Quad(v)$.
By \Cref{prop_epssupport},
\[
\vep_B^\cC(v)=\omega_{B}(v)=v(t)=b.
\]
Moreover, by \Cref{lem_proxvalue},
\[
\begin{aligned}
\vep_A^\cC(v)
&=\omega_{A}(v)-\sum_{\substack{A \subset X\subseteq B}}\omega_{X}(v)\\
&=v(E_A^B)-\omega_{B}(v)\\
&=v(z)-b=a.
\end{aligned}
\]
So we have
\[
e_\cC(i_\cC(\xi))
=ab_AA+bb_BB=\xi. 
\qedhere
\]
\end{proof}

\begin{prop}\label{prop_iCDeltaC}
$i_\cC(\Delta_\cC) \subseteq \cV_R$ for any finite cluster $\cC$.
\end{prop}

\begin{proof}
Take $\xi\in\Delta_\cC$ and set $v:=i_\cC(\xi)$.
By \Cref{prop_ei=id},
\[
\xi=e_\cC(v)=\sum_{A\in\cC}\vep_A^\cC(v)b_AA.
\]
Since $\xi\in\Delta_\cC$, we have
\[
\omega_{R}(v)
\overset{\ref{prop_bvepfml}}{=}\sum_{A\in\cC}b_A\vep_A^\cC(v)
=1.
\]
Thus $v\in\cV_R$.
\end{proof}

\begin{prop}\label{prop_morphfromdirsys}
For finite clusters $\cC, \cC'$ with $\cC \subseteq \cC'$,
we have $i_{\cC'} \circ \iota_{\cC' \cC}=i_\cC$.
\end{prop}

\begin{proof}
We may assume that $\cC'=\cC\sqcup\{C\}$.
If $C$ is free, then $\iota_{\cC'\cC}$ is the inclusion map 
and so the assertion is immediate.

Assume that $C$ is satellite with $\Prox(C)=\{A,B\}$.
Then $A\leftrightarrow_\cC B$, and $\iota_{\cC'\cC}$ is the identity
outside $\widehat{\Delta}_{AB}$.
Take $\xi=\alpha b_AA+\beta b_BB\in\widehat{\Delta}_{AB}$ with $\alpha,\beta>0$.
By definition, $i_\cC(\xi)=\mono[A,B;\alpha,\beta]$.

If $\alpha>\beta$, then $\iota_{\cC'\cC}(\xi)=(\alpha-\beta)b_AA+\beta b_CC$.
So we have 
\[
\begin{aligned}
i_{\cC'}(\iota_{\cC'\cC}(\xi))
&=\mono[A,C;\alpha-\beta,\beta]\\
&\overset{\ref{prop_monoquadtr}}{=}\mono[A,B;\alpha,\beta]
=i_\cC(\xi).
\end{aligned}
\]
The $\alpha<\beta$ case is similar.

If $\alpha=\beta$, then $\iota_{\cC'\cC}(\xi)=\alpha b_CC$.
Hence
\[
i_{\cC'}(\iota_{\cC'\cC}(\xi))
=\alpha\ord_C
=\mono[A,B;\alpha,\alpha]=i_\cC(\xi). 
\qedhere
\]
\end{proof}

\begin{prop}\label{prop_iC_continuity}
For every finite cluster $\cC$, the map $i_\cC$ is continuous.
\end{prop}

\begin{proof}
It suffices to show that the function $\vph: \widehat{\Delta}_\cC \ni \xi \mapsto (i_\cC(\xi))(f) \in [0,\infty]$ is continuous for any fixed $f\in R\setminus\{0\}$.
The $\cC=\{R\}$ case is obvious, so we may assume that $|\cC| \ge 2$.
Take $A,B\in\cC$ with $A\leftrightarrow_\cC B$ and set
$C:=\sat(A,B)$.
Write $E_A^C=xC$, $E_B^C=yC$, 
and take a polynomial expansion $f=\sum_k a_kx^{m_k}y^{n_k}$ in $x,y$.
For $s,t \ge 0$ with $(s,t) \neq (0,0)$, we have
\[
\vph(sA+tB)
=\min_k\left(\frac{m_ks}{b_A}+\frac{n_kt}{b_B}\right),
\]
which is continuous in $(s,t)$.
So $\vph$ is continuous on $\widehat{\Delta}_{AB}$.
As a consequence, $\vph$ is continuous on $\widehat{\Delta}_\cC$.
\end{proof}

\begin{defn}\label{defn_univ_emb_map}
Due to \Cref{prop_iCDeltaC} and \Cref{prop_morphfromdirsys},
the continuous maps 
\[
\{i_\cC: \widehat{\Delta}_\cC \to \widehat{\cV}_R\}_\cC
\]
induce a continuous map
\[
i: \widehat{\Delta}^\circ_R \to \widehat{\cV}_R
\]
such that $i(\Delta^\circ_R) \subseteq \cV_R$.
Set 
\[
\widehat{\cV}^\circ_R:=i(\widehat{\Delta}^\circ_R),\quad 
\cV^\circ_R:=i(\Delta^\circ_R).
\]
\end{defn}

\subsection{A homeomorphism between $\cV_R$ and $\Delta_R$}

Let us show that $e$ is a homeomorphism.

\begin{lem}\label{lem_types_monomial_sequence}
Let $A\in\Omega_R$, let $x,y$ be a regular system of parameters of $A$,
and let $v=\mono_A[x,y;a,b]$ with $a,b>0$.
\begin{enumerate}[label=\rm{(\arabic*)}]
\item
If $a/b\in\bQ$, then $v$ is divisorial.
\item
If $a/b\notin\bQ$, then $v$ is irrational,
and $v=\mono[B,C;s,t]$ for some $B,C\in\Omega_R$ with $B \leftrightarrow C$ and $s,t>0$.
\end{enumerate}
\end{lem}

\begin{proof}
Set $A_i:=A_i^v$ as long as the quadratic transforms are two-dimensional.
Then we have
\[
\begin{cases}
A_1=A[y/x]_{(x,y/x)},\quad v=\mono_{A_1}[x,y/x;a,b-a] &\mbox{ if } a<b,\\
A_1=A[x/y]_{(x/y,y)},\quad v=\mono_{A_1}[x/y,y;a-b,b] &\mbox{ if } a>b,\\
v=a\ord_A &\mbox{ if } a=b.
\end{cases}
\]
If $a=b$, we stop here.
Otherwise, replace $A_0$ by $A_1$ and continue this process.
If $a/b\in\bQ$, this algorithm stops and so $v$ is divisorial.

Assume that $a/b\notin\bQ$ and $a<b$.
Then this algorithm does not stop and so $v$ is irrational.
Set 
\[
r:=\min\{k \in \bN_+ \mid b-ka<a\},\quad c:=b-ra.
\]
Then 
\[
v=\mono_{A_r}[x,y/x^r;a,c]
\]
and $E_{A_{r-1}}^{A_r}=(x)$.
Setting $z:=y/x^r$, we have
\[
v=\mono_{A_{r+1}}[x/z,z;a-c,c].
\]
Then $E_{A_{r-1}}^{A_{r+1}}=(x/z)$ and $E_{A_r}^{A_{r+1}}=(z)$ ,
so $v=\mono[A_{r-1},A_r;a-c,c]$.
\end{proof}

\begin{prop}\label{prop_qmchara}
The subset $\widehat{\cV}_R^\circ \subseteq \widehat{\cV}_R$ consists exactly of the quasimonomial valuations.
\end{prop}

\begin{proof}
By definition, $\widehat{\cV}_R^\circ$ consists of quasimonomial valuations.
Conversely, let $v \in \widehat{\cV}_R$ be a quasimonomial valuation.
If $v$ is divisorial, then obviously $v \in \widehat{\cV}_R^\circ$.
If $v$ is irrational, then \Cref{lem_types_monomial_sequence} implies that 
$v=\mono[B,C;s,t]$ for some $B,C \in \Omega_R$ and $s,t>0$.
Taking a finite cluster $\cC$ such that $B,C \in \cC$ and $B \leftrightarrow_\cC C$,
we have $v \in i_\cC(\widehat{\Delta}_\cC) \subseteq \widehat{\cV}_R^\circ$.
\end{proof}

\begin{lem}\label{lem_denseDeltacircimage}
The subset $e(\cV_R^\circ)=(e\circ i)(\Delta_R^\circ)$ is dense in $\Delta_R$.
\end{lem}

\begin{proof}
Fix $\xi=(\xi_\cC)_\cC \in\Delta_R$ and finite clusters $\cC_1,\ldots,\cC_r$.
Take a finite cluster $\cC$ containing $\cC_1 \cup \cdots \cup \cC_r$. 
Then $v:=i_\cC(\xi_\cC)$ satisfies
\[
e_{\cC_i}(v)
=(e_{\cC_i} \circ i_\cC)(\xi_\cC)
\overset{\ref{prop_morphtoinvsys}}{=}(\rho_{\cC_i \cC} \circ e_\cC \circ i_\cC)(\xi_\cC)
\overset{\ref{prop_ei=id}}{=}\rho_{\cC_i \cC}(\xi_\cC)=\xi_{\cC_i} \quad (1 \le i \le r).
\]
So the assertion follows.
\end{proof}

\begin{prop}[cf.~{\cite[Lemma 1 (2)]{Gra07}}]\label{prop_val_germ_expansion}
Let $v\in\widehat{\cV}_R$.
For every $\xi\in\cG_R$, we have
\[
v(\xi)=\sum_{A\in\Quad(v)}\mu_A(\xi)\omega_A(v).
\]
\end{prop}

\begin{proof}
Both sides are additive under multiplication of germs, 
and the assertion is trivial for $\xi=(1)$. 
So we may assume that $\xi$ is irreducible.
Set $A_i:=R_i^v$.
By the definition of strict transforms,
\[
v(\xi^{A_i})
=\mu_{A_i}(\xi)\omega_{A_i}(v)
 +v(\xi^{A_{i+1}})
 \quad (i<\lambda(v)).
\tag{$*$}
\]
If $\Quad(v)$ is finite with $\lambda(v)=n$,
then $v=\omega_{A_n}(v)\ord_{A_n}$, so ($*$) gives
\[
\begin{aligned}
v(\xi)
&=\sum_{i=0}^{n-1}\mu_{A_i}(\xi)\omega_{A_i}(v)
  +v(\xi^{A_n})\\
&=\sum_{i=0}^{n}\mu_{A_i}(\xi)\omega_{A_i}(v).
\end{aligned}
\]
We may therefore assume that $\Quad(v)$ is infinite.
Similarly, if $\xi^{A_n}=(1)$ for some $n$, then ($*$) gives the desired formula.
So we may assume that $\xi^{A_i}\ne(1)$ for every $i$.
By \Cref{prop_proper_tr}, we have $A_i=R_i^\xi$ for every $i$.

By \Cref{prop_resolution_branch}, choose $N$ such that
$\xi^{(N)}=(y)$ is regular.
Choose $x\in A_N$ such that $x,y$ is a regular system
of parameters of $\widehat{A_N}$.
Since $(x)$ is transverse to $\xi^{(N)}$, 
it can be used as an exceptional parameter of $A_{N+1}$.
By \Cref{rmk_reg_transverse}, $\xi^{(N+1)}=(y/x)$ is regular and transverse
to $(x)$.
Repeating this argument, we obtain, for every $j\ge0$,
\[
\fm_{\widehat{A_{N+j}}}=(x,y/x^j),
\quad
\xi^{(N+j)}=(y/x^j).
\]
In particular, $x$ is an exceptional parameter of $A_{i+1}$
for every $i\ge N$, so $\omega_{A_i}(v)=v(x)>0$ for all $i \ge N$.
Thus $\sum_{A\in\Quad(v)}\mu_A(\xi)\omega_A(v)=\infty$.
Moreover, ($*$) gives $v(\xi)=\infty$.
So the desired formula holds.
\end{proof}

\begin{prop}\label{prop_valQuadeq}
Let $v,w \in \widehat{\cV}_R$.
If $\Quad(v)=\Quad(w)$ as weighted clusters,
then $v=w$.
\end{prop}

\begin{proof}
This follows from \Cref{prop_val_germ_expansion}.
\end{proof}

\begin{thm}\label{thm_geometricvaltree}
$e: \widehat{\cV}_R \to \widehat{\Delta}_R$ and $e|_{\cV_R}: \cV_R \to  \Delta_R$ are homeomorphisms.
\end{thm}

\begin{proof}
First we show that $e|_{\cV_R}$ is a homeomorphism.
Since each $\Delta_{\cC}$ is Hausdorff,
the projective limit $\Delta_R=\varprojlim_{\cC}\Delta_{\cC}$ is also Hausdorff.
Moreover, $\cV_R$ is compact by \Cref{prop_valtreecpt}.
Thus it is enough to show that $e|_{\cV_R}$ is bijective.

Since $\cV_R$ is compact and $\Delta_R$ is Hausdorff,
$e(\cV_R)$ is closed in $\Delta_R$.
On the other hand, it contains a subset
$e(\cV^\circ_R)$,
which is dense due to \Cref{lem_denseDeltacircimage}.
Therefore $e|_{\cV_R}$ is surjective.

Let $v,w\in\cV_R$ and assume that $e(v)=e(w)$.
Then $e_{\cC}(v)=e_{\cC}(w)$ 
for any finite cluster $\cC$.
In particular,
$\vep_A^{\cC}(v)=\vep_A^{\cC}(w)$ for any finite cluster $\cC$ and all $A \in \cC$.
By descending induction, we have $\omega_{A}(v)=\omega_{A}(w)$ for all $A \in \Omega_R$.
So we have $\Quad(v)=\Quad(w)$ as weighted clusters.
Then \Cref{prop_valQuadeq} implies that $v=w$.
Thus $e|_{\cV_R}$ is injective, and hence bijective.

Now we have natural homeomorphisms 
\[\widehat{\cV}_R \approx \bR_+ \times \cV_R,\quad 
\widehat{\Delta}_R \approx \bR_+ \times \Delta_R.\]
Since $e|_{\cV_R}$ is a homeomorphism,
it follows that $e$ is a homeomorphism.
\end{proof}

\subsection{Order}

\begin{defn}\label{defn_ord_Delta}
For any finite cluster $\cC$, 
equip $\Delta_\cC$ with the rooted tree structure with root $R$.
In addition, equip $\Delta_\cC$ with the metric such that 
the distance of $A,B \in \cC$ with $A \leftrightarrow_\cC B$ is $1/b_Ab_B$.
Then $\iota_{\cC'\cC}$ is an isometric embedding for any finite clusters $\cC \subseteq \cC'$,
so \Cref{prop_projlimtree} gives a rooted tree structure of $\Delta_R$.
Moreover, the inverse-limit topology coincides with the tree topology.
\end{defn}

\begin{lem}\label{lem_monocomparison}
Let $A \in \Omega_R$ and let $u,v \in U(A)$ such that 
\begin{itemize}
\item
$u(f) \le v(f)$ for any $f \in A$,
\item
$\omega_A(u)<\omega_A(v)$, and 
\item
there exists a regular parameter $x \in A$ such that $u(x)=v(x)<\infty$.
\end{itemize}
Take $y \in A$ such that $x,y$ is a regular system of parameters of $A$.
Then $u$ is a monomial valuation in $x,y$ at $A$.
\end{lem}

\begin{proof}
Suppose that $u(x) \le u(y)$.
Then 
\[
u(x)=\omega_A(u)<\omega_A(v)=\min\{v(x),v(y)\}=\min\{u(x),v(y)\},
\]
a contradiction.
So $u(x)>u(y)=\omega_A(u)$.

Set $\alpha:=u(x)$, $\beta:=u(y)$ and $u':=\mono_A[x,y;\alpha,\beta]$.
Clearly $u'\le u$.
Suppose that $u'< u$. 
Then there exists $f\in A$ such that $\gamma:=u'(f)<u(f)$.
Choose a polynomial expansion
\[
f=\sum_{(i,j) \in S}a_{ij}x^iy^j,\quad a_{ij} \in A^\times,
\]
where $S \subseteq \bN^2$ is a finite set. 
Set
\[
S_0:=\{(i,j)\in S\mid i\alpha+j\beta=\gamma\}.
\]
Let $(i_0,j_0)\in S_0$ be the element with the least second coordinate.
Set
\[
f_0:=\sum_{(i,j)\in S_0}a_{ij}x^iy^j,\quad
g:=\sum_{(i,j)\in S_0}a_{ij}x^iy^{j-j_0}.
\]
Then $u(f_0) \ge \min\{u(f_0-f),u(f)\}>\gamma$.
Since $f_0=y^{j_0}g$, we have $u(g)>\gamma-j_0\beta=i_0\alpha$.
For $(i,j) \in S_0 \setminus \{(i_0,j_0)\}$, we have 
\[
\begin{aligned}
v(a_{ij}x^iy^{j-j_0})
&=i\alpha+(j-j_0)v(y)\\
&>i\alpha+(j-j_0)\beta\\
&=i_0\alpha \\
&=v(a_{i_0j_0}x^{i_0}).
\end{aligned}
\]
So $v(g)=i_0\alpha<u(g)$, contradicting $u\le v$.
Therefore $u=u'$.
\end{proof}

\begin{lem}\label{lem_orderpreservequadseq}
Let $A \in \Omega_R$ and let $u,v\in U(A) \setminus \{v_A\}$.
Assume that $u \le v$ on $A$ and $\omega_A(u) = \omega_A(v)$.
\begin{enumerate}[label=\rm{(\arabic*)}]
\item
$Q_u(A)=Q_v(A)$.
\item
$u \le v$ on $Q_u(A)$.
\end{enumerate}
\end{lem}

\begin{proof}
Take a regular parameter $x \in A$ such that $v(x)=\omega_A(v)$.
Then
\[
\omega_A(u) \le u(x) \le v(x)=\omega_A(v)=\omega_A(u),
\]
so $u(x)=v(x)=\omega_A(u)=\omega_A(v)$.

Set $S:=A[\fm_{A}x^{-1}]$, then $u \le v$ on $S$.
Setting $\fp:=\ct_S(u)$, $\fq:=\ct_S(v)$, 
we have $\fp\subseteq\fq$.  
Since $Q_u(A)=S_\fp$ is two-dimensional, $\fp$ is maximal.
Thus $\fp=\fq$ i.e.~$Q_u(A)=Q_v(A)$, and $u\le v$ on $Q_u(A)$.
\end{proof}

\begin{prop}[cf.~{\cite[Theorem 18]{Gra07}}]\label{prop_orderquadratic}
Let $u,v\in\cV_R$.
Then $u<v$ if and only if one of the following holds.
\begin{enumerate}[label=\rm{(\Roman*)}]
\item
$\lambda(u)<\lambda(v)$ and
$(R_j^u,\omega_j^u)=(R_j^v,\omega_j^v)$
for $0\le j\le\lambda(u)$.
\item
There exists an integer
$1\le i\le\min\{\lambda(u),\lambda(v)\}$
such that
\[
(R_j^u,\omega_j^u)=(R_j^v,\omega_j^v)
\quad(0\le j<i),
\quad R_i^u=R_i^v,
\quad \omega_i^u<\omega_i^v,
\]
and there is a regular system of parameters $x,y$ of $R_i^u$
such that $x$ is an exceptional parameter of $R_i^u$ 
and $u$ is a monomial valuation in $x,y$ at $R_i^u$.
\end{enumerate}
\end{prop}

\begin{proof}
Set $A_i:=R_i^v$ and $\omega_i:=\omega_i^v$.
First, let us prove the necessity.
Assume that $u<v$ and set
$N:=\min\{\lambda(u),\lambda(v)\}$.
Starting with $u\le v$ on $R$ and
$\omega_0^u=\omega_0=1$, apply
\Cref{lem_orderpreservequadseq} repeatedly
as long as the weights agree.

Assume that the weights first differ at $i \in \llbracket 1,N\rrbracket$.
Then
\[
R_j^u=A_j \quad (0\le j \le i),
\quad \omega_j^u=\omega_j \quad (0 \le j < i),\quad 
u \le v \mbox{ on } A_i,\quad 
\omega_i^u<\omega_i.
\]
Take an exceptional parameter $x$ of $A_i$.
Then $u(x)=v(x)=\omega_{i-1}<\infty$.
Take $y\in A_i$ such that $x,y$ is a regular system
of parameters of $A_i$.
By \Cref{lem_monocomparison}, $u$ is a monomial valuation
in $x,y$ at $A_i$.
Thus (II) holds.

We may therefore assume that 
$(R_j^u,\omega_j^u)=(A_j,\omega_j)$ and $u \le v$ on $A_j$ 
for every $j \in \bN$ with $0 \le j \le N$.
Suppose that $N=\lambda(v)<\infty$.
Then $v=\omega_N\ord_{A_N}$, so
\[
u(f)\ge\omega_N\ord_{A_N}(f)=v(f)
\quad(f\in A_N).
\]
This gives $v\le u$ on $R$, contradicting $u<v$.
Hence either $\lambda(u)<\lambda(v)$ or
$\lambda(u)=\lambda(v)=\infty$ holds.
In the latter case,
$\Quad(u)=\Quad(v)$ as weighted clusters, so
\Cref{prop_valQuadeq} implies $u=v$, a contradiction.
Therefore $\lambda(u)<\lambda(v)$, and (I) holds.
This proves the necessity.

We next prove the sufficiency.
Assume that (I) holds and set $i:=\lambda(u)$.
Then $u=\omega_i\ord_{A_i}$.
Moreover, $v$ is centered at $A_i$ and
$\omega_i^u=\omega_i$.
Hence
\[
u(g)=\omega_i\ord_{A_i}(g) \le v(g) \quad(g\in A_i).
\]
Thus $u\le v$ on $R$.
Since $\lambda(u)<\lambda(v)$, we obtain $u<v$.

Finally, assume that (II) holds, and take $i,x,y$ as there.
Since
\[
u(x)=\omega_{i-1}=v(x)\ge\omega_i>\omega_i^u,
\]
we have
\[
u(y)=\omega_i^u<\omega_i\le v(y).
\]
Take any $g\in A_i\setminus\{0\}$ and choose a polynomial
expansion 
\[
g=\sum_{(r,s)\in S}c_{rs}x^r y^s,
\quad c_{rs}\in A_i^\times.
\]
Since $u$ is monomial in $x,y$, we obtain
\[
\begin{aligned}
v(g)
&\ge\min_{(r,s)\in S}\{r v(x)+s v(y)\}\\
&\ge\min_{(r,s)\in S}\{r u(x)+s u(y)\}\\
&=u(g).
\end{aligned}
\]
Thus $u\le v$ on $R$.
The strict inequality $\omega_i^u<\omega_i$
shows that $u\ne v$, so $u<v$.
\end{proof}

\begin{rmk}\label{rmk_omega_y}
As the above proof shows, if (II) holds,
then $u(x)=\omega_{i-1}^u>u(y)=\omega_i^u$.
\end{rmk}

\begin{lem}\label{lem_lowerintervalchain}
$(\cV_R)_{<w}:=\{v \in \cV_R \mid v<w\}$ is totally ordered for every $w \in \cV_R$.
\end{lem}

\begin{proof}
Set $A_i:=R_i^w$, $\omega_i:=\omega_i^w$.
For any $u \in (\cV_R)_{<w}$, \Cref{prop_orderquadratic} implies that 
there exists $i(u) \in \bN$ such that one of the following holds:
\begin{enumerate}[label=\rm{(\Roman*)}]
\item
$i(u)=\lambda(u)<\lambda(w)$ and $(R_j^u,\omega_j^u)=(A_j,\omega_j)$ 
for $0 \le j \le i(u)$.
\item
$1 \le i(u) \le \min\{\lambda(u),\lambda(w)\}$ and 
\[
(R_j^u,\omega_j^u)=(A_j,\omega_j) \quad (0 \le j <i(u)),\quad
R_{i(u)}^u=A_{i(u)},\quad 
\omega_{i(u)}^u<\omega_{i(u)},
\] 
and there is a regular system of parameters $x,y$ of $A_{i(u)}$
such that $x$ is an exceptional parameter of $A_{i(u)}$ 
and $u$ is a monomial valuation in $x,y$ at $A_{i(u)}$.
\end{enumerate}

Take $u,v\in (\cV_R)_{<w}$ and set $i:=i(u)$, $j:=i(v)$.
By symmetry, we may assume that $i \le j$.
Then $R_k^u=R_k^v=A_k$ for $k \le i$.

Assume first that $i<j$.
If $u$ satisfies (I), then $u < v$ by \Cref{prop_orderquadratic}.
If $u$ satisfies (II), 
let $x,y \in A_i$ be a regular system of parameters of $A_i$ 
such that $x$ is an exceptional parameter of $A_i$ 
and $u$ is a monomial valuation in $x,y$ at $A_i$.
By \Cref{rmk_omega_y}, $u(x)=\omega_{i-1}=v(x)$ and 
$u(y)=\omega_i^u<\omega_i \le v(y)$.
For $f \in A_i \setminus \{0\}$, choose a polynomial expansion 
\[
f=\sum_{(r,s)\in S}c_{rs}x^r y^s,
\quad c_{rs}\in A_i^\times.
\]
Then we have
\[
u(f)
=\min_{(r,s)\in S}\{ru(x)+su(y)\}
\le\min_{(r,s)\in S}\{rv(x)+sv(y)\}\le v(f).
\]
Thus $u \le v$.
We may therefore assume that $i=j$.

If both satisfy (I), 
then $u=v=v_{A_i}$.

If both satisfy (II), take a regular system of parameters $x,y$ of $A_i$ 
with $x$ an exceptional parameter.
Now $u \le w$ and $v \le w$ on $A_i$ by using \Cref{lem_orderpreservequadseq} repeatedly.
Applying \Cref{lem_monocomparison},
it follows that $u,v$ are monomial valuations in $x,y$ at $A_i$.
Moreover, $u(x)=v(x)$.
So they are comparable.

If, say, $u$ satisfies (II) and $v$ satisfies (I),
take a regular system of parameters $x,y$ of $A_i$ such that 
$x$ is an exceptional parameter and $u$ is a monomial valuation in $x,y$ at $A_i$.
Now $v=\omega_i\ord_{A_i}$, so $v(x)=v(y)=\omega_i$.
Moreover, by \Cref{rmk_omega_y}, we have 
\[
u(x)=w(x)=v(x)=\omega_{i-1},\quad u(y)=\omega_i^u<\omega_i=v(y).
\]
Since $u$ is monomial in $x,y$, we obtain $u\le v$.
This proves that $u,v$ are always comparable.
\end{proof}

\begin{lem}\label{lem_orderfinitegraph}
Let $\cC$ be a finite cluster.  For $\xi,\eta\in\Delta_\cC$, $\xi\le\eta$ if and only if  
$i_\cC(\xi)\le i_\cC(\eta)$.
\end{lem}

\begin{proof}
We first show, by induction on $|\cC|$, that $i_\cC: \Delta_\cC \to \cV_R$
preserves the order.
Let $\cC'=\cC\sqcup\{B\}$ and assume that $i_\cC$ preserves the order.

If $B$ is satellite, then $\iota_{\cC'\cC}: \Delta_\cC \to \Delta_{\cC'}$ is an 
order isomorphism.
So $i_{\cC'}=i_{\cC} \circ \iota_{\cC'\cC}^{-1}$ is order-preserving.

Assume that $B$ is free and $\Prox(B)=\{A\}$.
Then $\Delta_{\cC'}$ is obtained by attaching an edge
$\Delta_{AB}$ to $\Delta_{\cC}$ at $A$.
Set $\alpha:=b_A^{-1}$.
Since $B$ is free, $b_B=b_A=\alpha^{-1}$.
Set $C:=\sat(A,B)$.
Choose exceptional parameters $x, z$ of $B, C$, respectively.
Then $E_A^C=(E_A^B)^C=(x/z)C$ and $E_B^C=zC$ 
by \Cref{prop_quadtrprox,prop_transofexceptional}.
For $(1-t)A+tB \in \Delta_{\cC'}$ with $t \in (0,1)$,
we have
\[
\begin{aligned}
i_{\cC'}((1-t)A+tB)
&=\mono[A,B;(1-t)\alpha,t\alpha] \\
&=\mono_C[x/z,z;(1-t)\alpha,t\alpha] \\
&=\mono_B[x,z;\alpha,t\alpha].
\end{aligned}
\]
Note that this equality also holds for $t=1$.
So $i_{\cC'}|_{(A,B]}$ is order-preserving.
Moreover, for $t \in (0,1]$ and $f\in B$, the $x$-adic
order gives
\[
\alpha\ord_{xB}(f)\le\mono_B[x,z;\alpha,t\alpha](f),
\]
and $\ord_{xB}|_R=\ord_A$.
Thus $i_{\cC'}$ is order-preserving.
We conclude that $i_\cC$ is order-preserving for any finite cluster $\cC$.

Suppose that  $i_\cC(\xi)\le i_\cC(\eta)$ but $\xi\not\le\eta$ 
for some finite cluster $\cC$ and  $\xi,\eta \in \Delta_\cC$.
Set $\zeta:=\xi \wedge \eta \in \Delta_\cC$.
Since $i_\cC$ is order-preserving and injective, we have $\eta \not\le \xi$ and 
$i_\cC(\zeta)<i_\cC(\xi)<i_\cC(\eta)$.
Set $S:=i_\cC([\zeta,\eta])\subseteq\cV_R$.
This is connected, since $[\zeta,\eta]$ is
connected and $i_\cC$ is continuous.
Now we have $S \cup \{i_\cC(\xi)\} \subseteq (\cV_R)_{\le i_\cC(\eta)}$, 
so $S\cup \{i_\cC(\xi)\}$ is totally ordered by \Cref{lem_lowerintervalchain}.

If $i_\cC(\xi)\notin S$, we can divide $S$ into
\[
S_-:=\{s\in S\mid s<i_\cC(\xi)\},\quad
S_+:=\{s\in S\mid i_\cC(\xi)<s\}.
\]
Then $i_\cC(\zeta) \in S_-$ and $i_\cC(\eta) \in S_+$.
Now we have
\[
S_-=\bigcup_{f\in R}
\{s\in S\mid s(f)<i_\cC(\xi)(f)\},\quad
S_+=\bigcup_{f\in R}
\{s\in S\mid s(f)>i_\cC(\xi)(f)\},
\]
so they are disjoint non-empty open subsets of $S$.
But this contradicts the connectedness of $S$.
Hence $i_\cC(\xi)\in S$, and injectivity gives
$\xi\in[\zeta,\eta]$, contradicting $\xi\not\le\eta$.
So the assertion follows.
\end{proof}

\begin{lem}\label{lem_ordercriterionfinite}
Let $\cC$ be a finite cluster. 
For $v\in\cV_R$, we have
\[
i_\cC(e_\cC(v))
=\max\{u\in i_\cC(\Delta_\cC)\mid u\le v\}.
\]
\end{lem}

\begin{proof}
Set $\eta:=e_\cC(v)$, $v':=i_\cC(\eta)$,
 $A_j:=R_j^v$ and $\omega_j:=\omega_j^v$.
Then $\cC\cap\Quad(v)=\{A_0,\ldots,A_n\}$ for some $n \ge 0$.
Set $M:=A_n$.

If $\Quad(v)\subseteq\cC$, \Cref{prop_epssupport} gives 
$\eta=\omega_M(v)b_MM$.
Since $\Quad(v)$ terminates at $M$, we obtain $v=\omega_M(v)\ord_M=v'$.
Thus the assertion holds in this case.
In what follows, assume that $\Quad(v)\not\subseteq\cC$
and set $M^+:=Q_v(M)$.

We first show that $v'\le v$.
If $M^+$ is free, then \Cref{prop_epssupport} implies that 
\[
\eta=\omega_M(v)b_MM,
\quad
v'=\omega_M(v)\ord_M.
\]
Since $v$ is centered at $M$, we have
\[
v'(f)=\omega_M(v)\ord_M(f)\le v(f)
\quad(f\in M).
\]
Hence $v'\le v$.

If $M^+$ is satellite, write
$\Prox(M^+)=\{A,M\}$.
Choose a regular system of parameters $x,y$ of $M^+$ such that 
$E_{A}^{M^+}=xM^+$ and $E_M^{M^+}=yM^+$.
By \Cref{prop_epssupport} and \Cref{lem_proxvalue},
\[
\eta=v(x)b_{A}A+v(y)b_MM,
\quad
v'=\mono_{M^+}[x,y;v(x),v(y)],
\]
which shows that 
$v'(f)\le v(f)$ for every $f\in M^+$.
In particular, $v'\le v$.
Thus $v'\le v$ in both cases.

By \Cref{prop_ei=id}, we have
\[
e_\cC(v')=e_\cC(i_\cC(\eta))
=\eta=e_\cC(v).
\]
Consequently,
$\vep_A^\cC(v')=\vep_A^\cC(v)$ for every $A\in\cC$.
By the definition of $\vep_A^\cC$ and descending induction on $\cC$,
we have $\omega_i^{v'}=\omega_i$ for every $i \in \llbracket 0,n\rrbracket$.

Take $\xi\in\Delta_\cC$ such that
$u:=i_\cC(\xi)\le v$.
We show that $u\le v'$.
If $u=v$, then \Cref{prop_ei=id} gives
\[
\xi=e_\cC(u)=e_\cC(v)=\eta,
\]
and hence $u=v'$.
We may therefore assume that $u<v$.
By \Cref{prop_orderquadratic}, one of the following three cases occurs.

\begin{enumerate}[label=\rm{(\Roman*)}]
\item
$i:=\lambda(u)\le n$ and
\[
(R_j^u,\omega_j^u)=(A_j,\omega_j)
\quad(0\le j\le i).
\]
Then we have
\[
u(f)=\omega_i\ord_{A_i}(f) \le v'(f) \quad (f \in A_i)
\]
 and hence $u \le v'$.

\item
There exists $i\in\llbracket 1,n\rrbracket$ such that
\[
(R_j^u,\omega_j^u)=(A_j,\omega_j)
\quad(0\le j<i),
\quad
R_i^u=A_i,
\quad
\omega_i^u<\omega_i,
\]
and there exists a regular system of parameters $x,y$ of $A_i$
such that $x$ is an exceptional parameter of $A_i$
and $u$ is monomial in $x,y$ at $A_i$.
By \Cref{rmk_omega_y}, we have
\[
u(x)=\omega_{i-1}=v'(x),\quad 
u(y)=\omega_i^u<\omega_i \le v'(y).
\]
Since $u$ is monomial in $x,y$, these inequalities imply
$u\le v'$.

\item
$n<\lambda(u)$ and
\[
(R_j^u,\omega_j^u)=(A_j,\omega_j)
\quad(0\le j\le n).
\]
Then $A_{n+1}=M^+$.
Applying \Cref{lem_orderpreservequadseq},
we have $Q_u(M)=M^+$.
Since $\cC$ is a cluster and $M^+\notin\cC$, we obtain
\[
\cC\cap\Quad(u)
=\cC\cap\Quad(v)
=\{A_0,\ldots,A_n\}.
\]
Together with the equality of weights along this sequence, this gives
\[
\omega_A(u)=\omega_A(v)
\quad(A\in\cC).
\]
Therefore $e_\cC(u)=e_\cC(v)=\eta$.
By \Cref{prop_ei=id},
\[
\xi=e_\cC(i_\cC(\xi))=e_\cC(u)=\eta,
\]
and hence
\[
u=i_\cC(\xi)=i_\cC(\eta)=v'.
\]
\end{enumerate}
Thus $u\le v'$ in all cases, proving the assertion.
\end{proof}

\begin{lem}\label{lem_ieineq}
Let $\cC$ be a finite cluster, $v \in \cV_R$ and $\xi \in \Delta_\cC$.
Then $i_\cC(\xi) \le v$ if and only if $\xi \le e_\cC(v)$.
\end{lem}

\begin{proof}
We have
\[
i_\cC(\xi)\le v
\overset{\ref{lem_ordercriterionfinite}}{\iff} 
i_\cC(\xi)\le i_\cC(e_\cC(v)) 
\overset{\ref{lem_orderfinitegraph}}{\iff} 
\xi\le e_\cC(v),
\]
as desired.
\end{proof}

\begin{prop}\label{prop_curve_val_dom}
For any $v \in \cV_R^\circ$, there exists $\xi\in\cG_R^{\irr}$ 
such that $v \le v_\xi$.
\end{prop}

\begin{proof}
Take $A \in \Omega_R$ such that $v \le v_A$, and set $\cC:=\Quad(A)$.
By \Cref{prop_transverse_exist,prop_lift_curve_germ}, there exists a germ $\xi \in \cG_R^{\irr}$ 
such that $\xi^A$ is transverse at $A$.
Then \Cref{prop_epssupport} gives $e_\cC(v_\xi)=A$, and
\Cref{lem_ieineq} gives $v \le v_A\le v_\xi$.
\end{proof}

\begin{prop}\label{prop_ordisom}
The homeomorphism $e|_{\cV_R}:\cV_R \to \Delta_R$ is an order isomorphism.
\end{prop}

\begin{proof}
By \Cref{thm_geometricvaltree},
$e|_{\cV_R}$ is a bijection.
Fix $v,w \in \cV_R$ and let us show the equivalence of  
$v \le w$ and $e(v) \le e(w)$.

First assume that $v\le w$.
For every finite cluster $\cC$,
\Cref{lem_ordercriterionfinite} gives
\[
i_\cC(e_\cC(v))\le v\le w.
\]
By \Cref{lem_ieineq}, we obtain $e_\cC(v)\le e_\cC(w)$.
Since the finite cluster $\cC$ is arbitrary, we obtain $e(v)\le e(w)$.

Conversely, assume that $e(v) \le e(w)$.
Now we have $e_\cC(v)\le e_\cC(w)$ for any finite cluster $\cC$.
Set $v_\cC:=i_\cC(e_\cC(v))$.
Then we have
\[
v_\cC
=i_\cC(e_\cC(v))
\overset{\ref{lem_orderfinitegraph}}{\le} i_\cC(e_\cC(w))
\overset{\ref{lem_ordercriterionfinite}}{\le} w.
\]

We claim that the net $(v_\cC)_\cC$ converges to $v$.
Fix a finite cluster $\cD$.
For every finite cluster $\cC\supset\cD$,
we have
\[
\begin{aligned}
e_\cD(v_\cC)
&\overset{\ref{prop_morphtoinvsys}}{=}\rho_{\cD\cC}(e_\cC(v_\cC))\\
&\overset{\ref{prop_ei=id}}{=}\rho_{\cD\cC}(e_\cC(v))\\
&=e_\cD(v).
\end{aligned}
\]
Thus $(e(v_\cC))_\cC$ converges to $e(v)$ in $\Delta_R$.
Since $e|_{\cV_R}$ is a homeomorphism by
\Cref{thm_geometricvaltree}, 
$(v_\cC)_\cC$ converges to $v$.

Since $v_\cC\le w$ for every
$\cC$, for any $f\in R$ we have
\[
v(f)=\lim_\cC v_\cC(f)\le w(f).
\]
Hence $v\le w$.
Thus $e$ is an order isomorphism.
\end{proof}

\begin{cor}\label{cor_valtreetopology}
$\cV_R$ is a chain-complete dense rooted tree,
and its topology coincides with the tree topology.
\end{cor}

\begin{proof}
Now $\Delta_R$ is chain-complete, dense, 
and its topology coincides with the tree topology (cf.~\Cref{prop_projlimtree}).
Now $e: \cV_R \to \Delta_R$ is both a homeomorphism and an order isomorphism,
so the assertion follows.
\end{proof}

\section{Skewness parametrization}

In this section, we define the skewness of valuations 
and prove our main results.

\subsection{Recursive definition of skewness}

\begin{defn}\label{defn_degofpts}
For $A\in\Omega_R$, set $d_A:=[\kappa_A:\kappa_R]$.
\end{defn}

\begin{lem}\label{lem_donedge}
Let $A \in \Omega_R$ be a satellite point.
Then $d_A=d_{A^-}$.
Moreover, writing $\Prox(A)=\{B,C\}$ with $B<C$ in the rooted-tree order, 
we have $d_A=d_C$.
\end{lem}

\begin{proof}
We may write $A=A^-[y/x]_{(x,y/x)}$ with $x,y$ a regular system of parameters of $A^-$,
so $\kappa_{A^-} = \kappa_A$.

We show the second assertion by induction on $|\Quad(A)|$.
Assume that the second assertion holds for $B$.
If $A^-=C$, there is nothing to prove.
So we may assume that $A^-=B$.
Then $C\prec B$ and $B$ is satellite.
The induction hypothesis gives $d_B=d_C$, hence $d_A=d_C$.
\end{proof}

\begin{defn}\label{defn_parameters_infinitely_near}
Define $\alpha_A\in\bQ_{>0}$ recursively by
\[
\alpha_R:=1,\quad
\alpha_A:=
\begin{cases}
\displaystyle\alpha_{A^-}+\frac1{d_Ab_A^2} 
	&\mbox{ if $A$ is free and $A \neq R$},\\
\displaystyle\frac{b_B}{b_A}\alpha_B+\frac{b_C}{b_A}\alpha_C 
	&\mbox{ if $A$ is satellite with $\Prox(A)=\{B,C\}$}.
\end{cases}
\]
\end{defn}

\begin{prop}\label{prop_edge_skewness_graph}
For $A,B \in \Omega_R$ with $A\leftrightarrow B$ and $A<B$, we have
\[
\alpha_B-\alpha_A=\frac1{d_Bb_Ab_B}.
\]
In particular, $\alpha_A<\alpha_B$.
\end{prop}

\begin{proof}
We show the assertion by induction on the size of the smallest finite cluster containing $A$ and $B$.

Assume that $A \prec B$.
If $B$ is free, then $B^-=A$ and the assertion is obvious.
So we may assume that $B$ is satellite.
Then $\Prox(B)=\{A,C\}$ with $A<B<C$.
By the induction hypothesis, $\alpha_C-\alpha_A=1/d_Cb_Ab_C$.
Moreover, $d_B=d_C$ by \Cref{lem_donedge}.
Then
\[
\alpha_B-\alpha_A
=\frac{b_C}{b_B}(\alpha_C-\alpha_A)
=\frac{1}{d_Cb_Ab_B}
=\frac{1}{d_Bb_Ab_B}.
\]

Next, assume that $B \prec A$.
Note that $A$ is satellite since $A<B$.
So $\Prox(A)=\{B,C\}$ with $C<A<B$.
By the induction hypothesis, $\alpha_B-\alpha_C=1/d_Bb_Bb_C$.
Then
\[
\alpha_B-\alpha_A
=\frac{b_C}{b_A}(\alpha_B-\alpha_C)
=\frac{1}{d_Bb_Ab_B}.
\]
So the assertion holds in any case.
\end{proof}

\begin{defn}\label{defn_skewness_cluster}
For a finite cluster $\cC$, define
$\alpha_\cC:\Delta_\cC\to[1,\infty)$ by
$\alpha_\cC(A)=\alpha_A$ and affinely on every edge.

\end{defn}

\begin{lem}\label{lem_cluster_skewness_compatible}
For finite clusters $\cC \subseteq \cC'$, we have 
$\alpha_{\cC'}\circ\iota_{\cC'\cC}=\alpha_\cC$.
\end{lem}

\begin{proof}
We may assume that $\cC'=\cC \sqcup \{C\}$.
The assertion is clear if $C$ is free, so we may assume that $C$ is satellite 
with $\Prox(C)=\{A,B\}$.
Then the assertion is checked by a direct calculation (cf.~\Cref{rmk_satellite_inj_map}).
\end{proof}

\begin{defn}\label{defn_skewness}
Due to \Cref{lem_cluster_skewness_compatible},
the functions $\alpha_\cC$ for finite clusters $\cC$ are glued to the function $\alpha: \Delta_R^\circ \to [1,\infty)$.
Extend it to $\Delta_R$ by setting 
\[
\alpha(\xi):=\sup\{\alpha(\eta) \mid \eta \in \Delta_R^\circ,\ \eta \le \xi\}.
\]
For $v \in \cV_R$, set $\alpha(v):=\alpha(e(v))$,
which is called the \textit{skewness} of $v$.
\end{defn}

\begin{thm}\label{thm_graph_parametrizations}
The map $\alpha:\cV_R\to[1,\infty]$ is an order-preserving
parametrization of the rooted tree $\cV_R$.
\end{thm}

\begin{proof}
Fix $v \in \cV_R$.
By \Cref{prop_edge_skewness_graph} and the definition of $\alpha$,
the restriction $\alpha|_{[o,v]}: [o,v] \to [1,\alpha(v)]$ is an order isomorphism.
\end{proof}

Divisorial valuations are characterized as quasimonomial valuations with rational skewness:

\begin{prop}\label{prop_qm_rational_skewness}
For $v\in\cV_R^\circ$,
$v$ is divisorial if and only if $\alpha(v) \in \bQ$.
\end{prop}

\begin{proof}
If $v$ is divisorial, then $v=v_A$ for some $A \in \Omega_R$.
Hence $\alpha(v)=\alpha_A \in \bQ$ by definition.

Conversely, assume that $\alpha(v)\in\bQ$.
By \Cref{prop_qmchara}, there exist a finite cluster $\cC$ and 
$\xi\in\Delta_\cC$ such that $v=i_\cC(\xi)$.
If $\xi$ is a vertex $A \in \cC$, then $v=v_A$.
Otherwise, write $\xi=(1-t)A+tB$ with $0<t<1$, where
$A,B \in \cC$, $A\leftrightarrow_\cC B$ and $A<B$.
By \Cref{prop_edge_skewness_graph}, we have
\[
\alpha(v)=(1-t)\alpha_A+t\alpha_B
         =\alpha_A+\frac{t}{d_Bb_Ab_B}.
\]
Thus $t\in\bQ$. 
Now we have
\[
v=i_\cC(\xi)=\mono[A,B;(1-t)/b_A,t/b_B].
\]
The ratio of the two weights is rational, so $v$ is divisorial
by \Cref{lem_types_monomial_sequence} (1).
\end{proof}

\subsection{Refined proximity matrices}

Our next goal is to relate the skewness to intersection multiplicities.
For it, we use the refined proximity matrices introduced by Lipman \cite{Lip94}.

\begin{defn}\label{defn_al_cluster}
An \textit{aligned finite cluster} is a finite cluster $\cC=\{A_i\}_{i=0}^n$ 
such that $A_0=R$, and $i<j$ for any $i,j \in \llbracket 0,n\rrbracket$ with $A_i \subset A_j$.
\end{defn}

\begin{defn}\label{defn_proximity_matrix}
Let $\cC=\{A_i\}_{i=0}^n$ be an aligned finite cluster.
The \textit{refined proximity matrix} of $\cC$ is
\[
P_{\cC}:=(p_{ij}^\cC)_{0\le i,j\le n},\quad 
p_{ij}^\cC:=
\begin{cases}
1 &\mbox{if } i=j, \\
-d_{A_j}/d_{A_i} &\mbox{if }A_i \prec A_j,\\
0&\mbox{otherwise}.
\end{cases}
\]
Set 
\[
D_{\cC}:=
\begin{pmatrix} 
d_{A_0} \\
 & \ddots \\
 & & d_{A_n}
\end{pmatrix},\quad
Q_{\cC}=(q_{ij}^\cC):=P_{\cC}^{-1},\quad
H_{\cC}=(h_{ij}^\cC):={}^t\!Q_\cC D_\cC Q_\cC.
\]
\end{defn}

\begin{lem}\label{lem_Q_cC_compute}
Let $\cC=\{A_i\}_{i=0}^n$ be an aligned finite cluster.
Then we have
\[
q_{ij}^\cC=\sum_{A_k \prec A_j}\frac{d_{A_j}}{d_{A_k}}q_{ik}^\cC+\delta_{ij} \quad (0 \le i,j \le n).
\]
\end{lem}

\begin{proof}
Since $Q_{\cC}P_{\cC}=E$, 
we have
\begin{align*}
\delta_{ij}
&=\sum_k q_{ik}^\cC p_{kj}^\cC \\
&=q_{ij}^\cC-\sum_{A_k \prec A_j}\frac{d_{A_j}}{d_{A_k}}q_{ik}^\cC. \qedhere
\end{align*}
\end{proof}

\begin{lem}\label{lem_first_row_weighted_proximity}
Let $\cC=\{A_i\}_{i=0}^n$ be an aligned finite cluster.
Then we have
\[
q_{0j}^\cC=d_{A_j}b_{A_j} \quad (0 \le j \le n).
\]
\end{lem}

\begin{proof}
We prove it by induction on $j$.
The assertion is clear for $j=0$,
so assume that $j \in \llbracket 1,n\rrbracket$ and the assertion holds for smaller integers.
By the induction hypothesis and \Cref{lem_Q_cC_compute}, we have
\begin{align*}
q_{0j}^\cC
&=\sum_{A_k \prec A_j}\frac{d_{A_j}}{d_{A_k}}q_{0k}^\cC \\
&=\sum_{A_k \prec A_j}\frac{d_{A_j}}{d_{A_k}}d_{A_k}b_{A_k} \\
&=d_{A_j}\sum_{A_k \prec A_j}b_{A_k} \\
&=d_{A_j}b_{A_j}.  \qedhere
\end{align*}
\end{proof}

\begin{lem}\label{lem_proximitykernel}
Let $\cC=\{A_i\}_{i=0}^n$ be an aligned finite cluster.
Then, for any $A_i,A_j\in\cC$,
\[
\alpha(A_i\wedge A_j)
=
\frac{h_{ij}^{\cC}}
{d_{A_i}b_{A_i}d_{A_j}b_{A_j}}.
\]
\end{lem}

\begin{proof}
We prove the assertion by induction on $n$.
If $n=0$, the assertion is obvious.

Assume that $n\ge 1$ and that the assertion holds
for $\cC':=\cC\setminus\{A_n\}$.
Set
\[
d_i:=d_{A_i},\quad
b_i:=b_{A_i},\quad
w_i:=d_ib_i,\quad 
K_{ij}:=\frac{h_{ij}^{\cC}}{w_iw_j},\quad
K'_{ij}:=\frac{h_{ij}^{\cC'}}{w_iw_j}.
\]
Set
\[
\bsr:=
\begin{pmatrix}
r_0 \\ \vdots \\r_{n-1}
\end{pmatrix},\quad 
r_k:=
\begin{cases}
d_n/d_k &\mbox{if } A_k\prec A_n,\\
0 &\mbox{otherwise}.
\end{cases}
\]
Then
\[
P_{\cC}
=
\begin{pmatrix}
P_{\cC'}&-\bsr\\
0&1
\end{pmatrix},\quad
Q_{\cC}
=
\begin{pmatrix}
Q_{\cC'}&Q_{\cC'}\bsr\\
0&1
\end{pmatrix}.
\]
So we have
\[
H_{\cC}
=
\begin{pmatrix}
{}^t\!Q_{\cC'} & 0 \\
{}^t\!\bsr {}^t\!Q_{\cC'} & 1
\end{pmatrix}
\begin{pmatrix}
D_{\cC'}&0\\
0&d_n
\end{pmatrix}
\begin{pmatrix}
Q_{\cC'}&Q_{\cC'}\bsr\\
0&1
\end{pmatrix}
=
\begin{pmatrix}
H_{\cC'}&H_{\cC'}\bsr\\
{}^t\bsr H_{\cC'}&{}^t\bsr H_{\cC'}\bsr+d_n
\end{pmatrix}.
\tag{1}
\]
By the induction hypothesis, we have
\[
K_{ij}=K'_{ij}=\alpha(A_i \wedge A_j)
\quad (0\le i,j \le n-1).
\tag{2}
\]

Thus it remains to show that
\[
K_{in}=\alpha(A_i\wedge A_n)
\quad (0\le i<n),\quad 
K_{nn}=\alpha_{A_n}.
\]
By (1) and (2), we have
\[
K_{in}=\sum_{A_k\prec A_n}
\frac{b_k}{b_n}\alpha(A_i \wedge A_k) \quad (0 \le i \le n-1)
\tag{3}
\]
and 
\[
K_{nn}=\sum_{A_k,A_l\prec A_n}\frac{b_kb_l}{b_n^2}\alpha(A_k \wedge A_l)
+\frac{1}{d_nb_n^2}.
\tag{4}
\]

First, assume that $A_n$ is free with
$\Prox(A_n)=\{A_k\}$.
Then $b_n=b_k$ and $A_k<A_n$.
Moreover, $A_i\wedge A_n=A_i\wedge A_k$ for $i \in \llbracket 0,n-1\rrbracket$.
Hence
\[
K_{in}
\overset{(3)}{=}\alpha(A_i\wedge A_k)
=\alpha(A_i\wedge A_n) \quad (0 \le i \le n-1)
\]
and
\[
K_{nn}
\overset{(4)}{=}\alpha_{A_k}+\frac{1}{d_nb_n^2}
=\alpha_{A_n}.
\]

Next, assume that $A_n$ is satellite.
Write $\Prox(A_n)=\{B,C\}$ with $B<C$.
By \Cref{lem_donedge}, $d_n=d_C$.
Set $s:=b_B/b_n$, $t:=b_C/b_n$.
Then 
\[
\alpha_{A_n}
=
s\alpha_B+t\alpha_C.
\tag{5}
\]
Fix $0 \le i \le n-1$.
If $A_i$ belongs to the component of
$\Delta_{\cC'}\setminus(B,C)$ containing $C$,
then
\[
A_i\wedge B=B,\quad
A_i\wedge C=C,\quad
A_i\wedge A_n=A_n.
\]
Thus 
\[
K_{in}
\overset{(3)}{=}s\alpha_B+t\alpha_C
\overset{(5)}{=}\alpha_{A_n}
=\alpha(A_i\wedge A_n).
\]
Otherwise, $A_i$ belongs to the component
containing $B$, and
\[
A_i\wedge B
=
A_i\wedge C
=
A_i\wedge A_n.
\]
Hence
\[
K_{in}
\overset{(3)}{=}(s+t)\alpha(A_i\wedge A_n)
=\alpha(A_i\wedge A_n).
\]
Thus the assertion for $K_{in}$ holds
for every $i<n$.
Finally, we compute $K_{nn}$.
By \Cref{prop_edge_skewness_graph} and \Cref{lem_donedge},
\[
st(\alpha_C-\alpha_B)
=\frac{b_Bb_C}{b_n^2}
\frac{1}{d_nb_Bb_C}
=\frac{1}{d_nb_n^2}.
\]
So we have
\[
\begin{aligned}
K_{nn}
&\overset{(4)}{=}s^2\alpha_B+2st\alpha_B+t^2\alpha_C+\frac{1}{d_nb_n^2}\\
&=\alpha_B+t^2(\alpha_C-\alpha_B)+\frac{1}{d_nb_n^2} \\
&=
\alpha_B
+t^2(\alpha_C-\alpha_B)+st(\alpha_C-\alpha_B) \\
&=
\alpha_B+t(\alpha_C-\alpha_B)\\
&=
s\alpha_B+t\alpha_C\\
&=
\alpha_{A_n}.
\end{aligned}
\]
This completes the induction.
\end{proof}

\subsection{Skewness and intersection multiplicity}

\begin{lem}[{\cite[Corollary (6.6)]{MF11}}]\label{lem_curvette_column}
Let $\cC=\{A_i\}_{i=0}^n$ be an aligned finite cluster 
and let $\xi \in \cG^{\irr}_R$ such that $\xi^{A_r}$ is transverse at $A_r$ and $\Quad(v_\xi) \cap \cC=\Quad(A_r)$ for some $0 \le r \le n$.
Set $\mu(\xi):={}^t\!(\mu_{A_0}(\xi),\ldots,\mu_{A_n}(\xi))$.
Then
\[
\mu(\xi)=\mu_{A_r}(\xi) Q_{\cC}\bse_r,
\]
where $\bse_r$ is the $r$-th standard vector.
In particular, $o(\xi)=\mu_{A_r}(\xi) d_{A_r}b_{A_r}$.
\end{lem}

\begin{proof}
Take any $A \in\Quad(v_\xi)$.
By \Cref{prop_irrstrtr}, we may regard $\cV(\xi)=\cV(\xi^A)$.
Then \Cref{prop_relmultval} gives $m_\xi=d_Am_{\xi^A}$ and 
\[
\omega_A(m_\xi)=d_A \mu_{A}(\xi).
\]
For $A \in \cC \setminus \Quad(v_\xi)$, both sides of the second equality
are zero by \Cref{prop_proper_tr}. 
Thus this equality holds for every
$A \in \cC$.

By assumption, $A_r$ is the last point of
$\cC\cap\Quad(v_\xi)$ and $Q_\xi(A_r)$ is free.
For $0 \le i \le n$, we have
\[
\begin{aligned}
\mu_{A_i}(\xi)
-\sum_{\substack{A_k\in\cC\\ A_i\prec A_k}}\frac{d_{A_k}}{d_{A_i}}\mu_{A_k}(\xi)
&=\frac{1}{d_{A_i}}\left(\omega_{A_i}(m_\xi)-\sum_{\substack{A_k\in\cC\\ A_i\prec A_k}}\omega_{A_k}(m_\xi) \right) \\
&=\frac{1}{d_{A_i}}\vep_{A_i}^\cC(m_\xi) \\
&\overset{\ref{prop_epssupport}}{=}\frac{1}{d_{A_i}} \delta_{ir}\omega_{A_r}(m_\xi) \\
&=\delta_{ir}\mu_{A_r}(\xi).
\end{aligned}
\]
This means
\[
P_{\cC}\mu(\xi)=\mu_{A_r}(\xi)\bse_r.
\]
Multiplication by $Q_{\cC}$ proves the first assertion.
Taking the first coordinate and applying \Cref{lem_first_row_weighted_proximity} yields
\[
o(\xi)
=\mu_{A_r}(\xi)q_{0r}^{\cC}
=\mu_{A_r}(\xi)d_{A_r}b_{A_r}. \qedhere
\]
\end{proof}

\begin{thm}\label{thm_curve_contact}
Let $\xi, \eta \in \cG^{\irr}_R$ with $\xi \neq \eta$.
Then
\[
\alpha(v_\xi\wedge v_\eta)
=\frac{(\xi\cdot \eta)_R}{o(\xi)o(\eta)}.
\]
\end{thm}

\begin{proof}
Let $N_0 \ge 0$ be the largest integer such that $R_{N_0}^\xi = R_{N_0}^\eta$ 
(cf.~\Cref{cor_separation_germs}).
By \Cref{prop_eventual_curvette}, there exists $N \ge N_0$ such that 
$\xi^{(N)},\eta^{(N)}$ are curvettes.
Set 
\[
A_i:=
\begin{cases}
R_i^{(\xi)} & (0 \le i \le N),\\
R_{i+N_0-N}^{(\eta)} & (N+1 \le i \le 2N-N_0)
\end{cases}
\]
Then $\cC:=\{A_i\}_{i=0}^{2N-N_0}$ is an aligned finite cluster such that 
$\Quad(v_\xi) \cap \cC=\Quad(A_i)$, $\Quad(v_\eta) \cap \cC=\Quad(A_j)$ and,
setting $i:=N$, $j:=2N-N_0$, $\xi^{A_i},\eta^{A_j}$ are curvettes.
Then we have $e(v_\xi\wedge v_\eta)=A_i\wedge A_j$.
Set $\mu(\xi):={}^t\!(\mu_{A_0}(\xi),\ldots,\mu_{A_{2N-N_0}}(\xi))$ and 
$\mu(\eta):={}^t\!(\mu_{A_0}(\eta),\ldots,\mu_{A_{2N-N_0}}(\eta))$.
Then we have
\[
\frac{(\xi\cdot \eta)_R}{o(\xi)o(\eta)}
\overset{\ref{prop_noether_formula}}{=}
\frac{{}^t\mu(\xi)D_\cC \mu(\eta)}{o(\xi)o(\eta)}
\overset{\ref{lem_curvette_column}}{=}
\frac{{}^t\!(Q_{\cC}\bse_i)D_{\cC}(Q_{\cC}\bse_j)}{d_{A_i}b_{A_i}d_{A_j}b_{A_j}}
=
\frac{h_{ij}^{\cC}}{d_{A_i}b_{A_i}d_{A_j}b_{A_j}}
\overset{\ref{lem_proximitykernel}}{=}
\alpha(A_i\wedge A_j)
=
\alpha(v_\xi\wedge v_\eta). 
\qedhere
\]
\end{proof}

\subsection{Evaluation by curve germs}

\begin{lem}\label{lem_exceptional_parameter_order}
Let $A\in\Omega_R$ and let $\cC:=\{A_i\}_{i=0}^n$ be the
quadratic sequence from $R$ to $A$.
Then
\[
\ord_{A_j}(\fm_{A_i})
=
\frac{d_{A_i}}{d_{A_j}}q_{ij}^{\cC} \quad (0\le  i\le j\le n).
\]
\end{lem}

\begin{proof}
Fix $j\in\llbracket 0,n\rrbracket$ and set $v:=\ord_{A_j}$.
\Cref{prop_epssupport} gives $\vep_{A_i}^{\cC}(v)=\delta_{ij}$ 
for $0\le i\le n$.
Set
\[
a_i:=\frac{d_{A_j}}{d_{A_i}}\omega_{A_i}(v) \quad (0 \le i \le n),
\quad
\bsa:={}^{t}(a_0,\ldots,a_n).
\]
The $i$-th coordinate of $P_{\cC}\bsa$ is
\[
\begin{aligned}
a_i-\sum_{A_i\prec A_k}\frac{d_{A_k}}{d_{A_i}}a_k
&=
\frac{d_{A_j}}{d_{A_i}}
\left(
\omega_{A_i}(v)
-\sum_{A_i\prec A_k}\omega_{A_k}(v)
\right)\\
&=
\frac{d_{A_j}}{d_{A_i}}\vep_{A_i}^{\cC}(v) \\
&=\delta_{ij}.
\end{aligned}
\]
Thus $P_{\cC}\bsa=\bse_j$.
Since $Q_{\cC}=P_{\cC}^{-1}$,
we obtain $\bsa=Q_{\cC}\bse_j$, and therefore
\[
\ord_{A_j}(\fm_{A_i})
=\omega_{A_i}(v)
=\frac{d_{A_i}}{d_{A_j}}a_i
=\frac{d_{A_i}}{d_{A_j}}q_{ij}^{\cC}
\quad (0\le i\le j). 
\qedhere
\]
\end{proof}

\begin{lem}\label{lem_curvette_intersection}
Let $A\in\Omega_R$, $\xi\in\cG_R$, and $\eta\in\cG^{\irr}_R$.
Assume that $\eta^A$ is transverse at $A$ and
that its tangent direction at $A$ avoids
the tangent directions of the irreducible
components of $\xi^A$.
Then
\[
(\xi \cdot \eta)_R
=d_A\ord_A(\xi)\mu_A(\eta).
\]
\end{lem}

\begin{proof}
Let $\cC:=\{A_i\}_{i=0}^n$ be the quadratic sequence from $R$ to $A$.
Set $r_i:=\mu_{A_i}(\xi)$.
By \Cref{lem_curvette_column},
\[
\mu_{A_i}(\eta)
=\mu_A(\eta)q_{in}^\cC \quad (0 \le i \le n).
\]
Thus \Cref{prop_noether_formula} and the assumption give
\[
(\xi \cdot \eta)_R
=\sum_{i=0}^n d_{A_i}\mu_{A_i}(\xi)\mu_{A_i}(\eta)
=\mu_A(\eta)\sum_{i=0}^n d_{A_i}q_{in}^\cC r_i.
\]
For $i<n$, let $x_i$ be an exceptional parameter of $A_{i+1}$.
\Cref{lem_exceptional_parameter_order} gives
\[
\ord_A(x_i)
=\frac{d_{A_i}}{d_A}q_{in}^\cC.
\]
Write $\xi=(f)$.
Then we may write
\[
f=u f_n\prod_{i=0}^{n-1}x_i^{r_i}
\]
in $\widehat A$, where $u$ is a unit
and $f_n$ generates $\xi^A$.
Consequently,
\begin{align*}
\ord_A(\xi)
&=r_n+\sum_{i=0}^{n-1}
r_i\ord_A(x_i)\\
&=\frac1{d_A}\sum_{i=0}^n d_{A_i}q_{in}^\cC r_i \\
&=\frac{(\xi \cdot \eta)_R}{d_A \mu_A(\eta)}.  \qedhere
\end{align*}
\end{proof}

\begin{lem}\label{lem_curvette_evaluation}
Let $A\in\Omega_R$ and $\xi \in \cG_R$.
Then there exists $\eta \in \cG^{\irr}_R$ satisfying the following conditions:
\begin{enumerate}[label=\rm{(\arabic*)}]
\item
$\eta^A$ is transverse at $A$.
\item
The tangent direction of $\eta$ at $A$ avoids the tangent directions
of the irreducible components of $\xi^A$.
\item
$v_\eta(\xi)=v_A(\xi)$.
\end{enumerate} 
\end{lem}

\begin{proof}
Using \Cref{prop_transverse_exist,prop_lift_curve_germ}, there exists $\eta \in \cG_R^{\irr}$
satisfying (1) and (2).
By \Cref{lem_curvette_intersection}, we have 
$(\xi\cdot\eta)_R=d_A\ord_A(\xi)\mu_A(\eta)$.
On the other hand, \Cref{lem_curvette_column} gives 
$o(\eta)=\mu_A(\eta)d_A b_A$.
Therefore
\[
v_\eta(\xi)
=\frac{(\xi \cdot \eta)_R}{o(\eta)}
=\frac{\ord_A(\xi)}{b_A}
=v_A(\xi). 
\qedhere
\]
\end{proof}

\begin{lem}\label{lem_cpl_eval_conti}
For every $\phi\in\widehat R$, the function 
$\cV_R\ni v \mapsto v(\phi) \in [0,\infty]$ 
is continuous.
\end{lem}

\begin{proof}
For each $N\in\bN_+$, choose $f_N\in R$ such that
$\phi-f_N\in\fm_{\widehat R}^N$.
Since $v(\fm_R)=1$ for every $v\in\cV_R$, we have
$v(\phi-f_N)\ge N$, and hence
\[
\min\{v(\phi),N\}=\min\{v(f_N),N\}.
\]
The right-hand side is continuous in $v$.
For any $a\in[0,\infty)$, choosing $N>a$, we have
\[
\begin{aligned}
\{v \in \cV_R \mid v(\phi)<a\}
&=\{v \in \cV_R \mid \min\{v(\phi),N\}<a\},\\
\{v \in \cV_R \mid v(\phi)>a\}
&=\{v \in \cV_R \mid \min\{v(\phi),N\}>a\}.
\end{aligned}
\]
Thus both sets are open, which proves the assertion.
\end{proof}

\begin{thm}\label{thm_tree_transform}
Let $\xi \in \cG^{\irr}_R$ and let $v\in\cV_R$.
Then
\[
v(\xi)=o(\xi)\alpha(v\wedge v_\xi).
\]
\end{thm}

\begin{proof}
Assume first that $v=v_A$ is divisorial.
Using \Cref{lem_curvette_evaluation},
take $\eta \in \cG^{\irr}_R$ such that 
$\eta^A$ is transverse at $A$,
the tangent direction of $\eta^A$ at $A$ avoids that of $\xi^A$,
and $v_\eta(\xi)=v_A(\xi)$.
By \Cref{thm_curve_contact},
\[
v_A(\xi)
=v_\eta(\xi)
=\frac{(\xi \cdot \eta)_R}{o(\eta)}
=o(\xi)\alpha(v_\eta \wedge v_\xi).
\]
By the choice of the tangent direction, $v_\eta \wedge v_\xi=v_A\wedge v_\xi$.
So the assertion follows in this case.

Next, consider an arbitrary $v \in \cV_R$.
By \Cref{prop_qm_rational_skewness},
we can take an increasing sequence of divisorial valuations $(v_i)_i \subseteq [o, v]$ converging to $v$.
The continuity of $\alpha$ on $[o, v]$ and \Cref{lem_cpl_eval_conti} imply that 
\[
v(\xi)
=
\lim_i v_i(\xi)
=o(\xi) \lim_i\alpha(v_i\wedge v_\xi)
=o(\xi)\alpha(v\wedge v_\xi). 
\qedhere
\]
\end{proof}

\subsection{Slope definition of skewness}

Finally, we see that the usual slope definition of the skewness 
is equivalent to the recursive definition.

\begin{defn}\label{def_skewness_R}
For $v\in\cV_R$, set
\[
\alpha'(v):=
\sup_{f\in\fm_R\setminus\{0\}}
\frac{v(f)}{o(f)}\ \in[1,\infty].
\]
\end{defn}

\begin{lem}\label{lem_skewness_completion}
For every $v\in\cV_R$ one has
\[
\alpha'(v)=
\sup_{f\in\fm_{\widehat R} \setminus \{0\}}
\frac{v(f)}{o(f)}.
\]
\end{lem}

\begin{proof}
Take any $\phi\in\fm_{\widehat R} \setminus \{0\}$ and set $r:=o(\phi)$.
For $N \in \bN_{>r}$,
choose $f_N\in R$ such that
$\phi-f_N\in\fm_{\widehat R}^{N}$.
Then $o(f_N)=r$.  
Since $v(\fm_R)=1$, we have $v(\phi-f_N)\ge N$.
If $v(\phi)<\infty$, then $v(f_N)/o(f_N)=v(\phi)/o(\phi)$ for $N \in \bN_{>v(\phi)}$.
Otherwise, $v(f_N)\ge N$ for all $N \in \bN_{>r}$ and so $\alpha'(v)=\infty$. 
So the assertion follows.
\end{proof}

\begin{thm}\label{thm_graph_alpha_equals_skewness}
We have $\alpha=\alpha'$.
\end{thm}

\begin{proof}
Take any $v \in \cV_R$.
Fix $f\in\fm_R \setminus \{0\}$ and take the irreducible decomposition 
in $\widehat{R}$:
\[
f=u\prod_{i=1}^r\phi_i^{n_i},
\quad u\in\widehat R^\times.
\]
Set $\xi_i:=(\phi_i)$.
Then we have $o(f)=\sum_i n_i o(\xi_i)$.
By \Cref{thm_tree_transform},
\[
v(f)=\sum_i n_i o(\xi_i)
\alpha(v\wedge v_{\xi_i})
\le o(f)\alpha(v).
\]
Hence $\alpha'(v)\le\alpha(v)$.

For the reverse inequality, fix  $w \in \cV_R^\circ$ with $w \le v$.
By \Cref{prop_curve_val_dom}, 
there exists $\xi \in \cG_R^{\irr}$ such that $v_\xi \ge w$.
\Cref{thm_tree_transform} gives $w(\xi)=o(\xi)\alpha(w)$.
By \Cref{lem_skewness_completion},
\[
\alpha'(v)
\ge\frac{v(\xi)}{o(\xi)}
\ge \frac{w(\xi)}{o(\xi)}
=\alpha(w).
\]
So we have
\[
\alpha(v)
=\sup_{\substack{w \in \cV_R^\circ\\w \le v}}\alpha(w) \le \alpha'(v).
\]
Thus $\alpha(v)=\alpha'(v)$.
\end{proof}

\end{document}